\documentclass[12pt,reqno]{amsart}
\usepackage[T1]{fontenc}
\usepackage{lmodern}
\usepackage{amsmath,amssymb,amsthm,mathtools,amscd, amsfonts, graphicx, color,mathrsfs,enumerate}
\usepackage[margin=1in]{geometry}
\usepackage[colorlinks=true,linkcolor=blue,citecolor=blue,urlcolor=blue]{hyperref}
\usepackage{exscale}
\usepackage[all]{xy}%XY-pic绘图
\usepackage{relsize}
\usepackage{pdfsync}%反向定位

\makeatletter
\@namedef{subjclassname@2020}{%
	\textup{2020} Mathematics Subject Classification}
\makeatother

\newtheorem{theorem}{Theorem}[section]
\newtheorem{lemma}[theorem]{Lemma}
\newtheorem{proposition}[theorem]{Proposition}
\theoremstyle{remark}
\newtheorem{remark}[theorem]{Remark}

\newcommand{\C}{\mathbb C}
\newcommand{\op}{\mathrm{op}}
\newcommand{\HS}{\mathrm{HS}}
\newcommand{\ind}{\mathbf 1}
\DeclareMathOperator{\tr}{tr}
\DeclareMathOperator*{\esssup}{ess\,sup}

\numberwithin{equation}{section}
\allowdisplaybreaks[4]

\begin{document}
\title[Hardy's inequalities with matrix weights]{Hardy's inequalities with matrix weights}
\date{December 14, 2026}
\author[J. Chen]{Jiale Chen}
\address{Jiale Chen, School of Mathematics and Statistics, Shaanxi Normal University, Xi'an 710119, China.}
\email{jialechen@snnu.edu.cn}

%\dedicatory{This paper is dedicated to Professor ABCD}
\thanks{This work was supported by National Natural Science Foundation (No. 12501170), Young Talent Fund of Association for Science and Technology in Shaanxi (No. 20260506) and the Fundamental Research Funds for the Central Universities (No. GK202601003) of China.}

\begin{abstract}
We characterize the $d\times d$ matrix weights $U,V$ on the half-line $(0,\infty)$ such that the Hardy operator $Tf(x)=\int_0^xf(t)\,dt$ is bounded from $L^p(U)$ to $L^q(V)$ for all $1\le p,q\le\infty$. For $p\le q$ the criterion is a uniform mixed characteristic on rectangles separated by a point. For $q<p$ it is an $\ell^r$ bound on local mixed characteristics over disjoint intervals, where $1/r=1/q-1/p$. We prove a positive kernel estimate by partitioning an interval according to the growth of cumulative norms and using induction on the dimension of the intermediate space. The bound depends only on the dimension $d$. When $p=q=2$, an energy estimate and a rank-one reduction yield the sharp lower and upper constants $1/\sqrt d$ and $2\sqrt d$ relative to the mixed characteristic.
\end{abstract}
\maketitle

\section{Introduction}

The classical Hardy inequality (see \cite[Theorem 330]{HLP}) states that if $p$ and $\eta$ satisfy $1\leq p<\infty$ and $p\eta>1$, then
$$\left(\int_0^{\infty}\left|\frac{1}{x^{\eta}}\int_0^xf(t)\,dt\right|^p\,dx\right)^{1/p}\leq\frac{p}{p\eta-1}\left(\int_0^{\infty}\left|\frac{1}{x^{\eta-1}}f(x)\right|^p\,dx\right)^{1/p},$$
and the indicated constant is the best possible.
For $\eta=1$ and $p>1$, this is Hardy's classical estimate from the 1920s for the integral averaging operator on $L^p(0,\infty)$. In 1958, Kac and Kre\u{\i}n~\cite{KK} initiated the investigation of a general weighted case of the above inequality. Given two weights $u,v$ (i.e. nonnegative measurable functions) on $(0,\infty)$, consider the two-weight Hardy inequality
\begin{equation}\label{two-weight}
\left(\int_0^{\infty}\left|v(x)\int_0^xf(t)\,dt\right|^q\,dx\right)^{1/q}\leq C
\left(\int_0^{\infty}|u(x)f(x)|^p\right)^{1/p}.
\end{equation}
Kac and Kre\u{\i}n \cite{KK} characterized the weights $u$ such that \eqref{two-weight} holds for the case $p=q=2$ and $v=1$. Later, Beesack \cite{Beesack} obtained a number of partial results for this weighted problem. Tomaselli \cite{Tomaselli}, Talenti \cite{Talenti} and Muckenhoupt \cite{Muckenhoupt} established a characterization of \eqref{two-weight} for the case $p=q$. Bradley \cite{Bradley} extended the characterization to $1\le p\le q<\infty$, for which a single supremum over cuts suffices. For $1\le q<p<\infty$, the first characterization, due to Maz'ya and Rozin, involved an integral condition with $1/r=1/q-1/p$ (unpublished joint work recorded in \cite[p. 63]{Mazya}). Sawyer \cite{Sawyer} treated both ranges in the more general setting of weighted Lebesgue and Lorentz norms, using a discrete condition when $q<p$. Sinnamon \cite{Sinnamon} used Halperin's level function to cover $0<q<1<p<\infty$, and Sinnamon and Stepanov \cite{SS} settled $0<q<p=1$. Bennett and Grosse-Erdmann \cite{BGE} studied the related inequalities for decreasing functions and sequences. Very recently, Gogatishvili and Pick \cite{GP} gave a unified elementary proof of the scalar criteria for $1\le p<\infty$ and $0<q<\infty$. In this paper, we consider the corresponding two-weight problem for vector-valued functions and matrix weights in the Banach range $1\le p,q\le\infty$.

Let $d\ge1$ and equip $\C^d$ with its Euclidean norm and inner product $z^*w$, conjugate linear in $z$. A matrix weight $W$ on $(0,\infty)$ is a measurable $d\times d$ matrix function, Hermitian positive definite almost everywhere, with both $W$ and $W^{-1}$ locally integrable on $(0,\infty)$. For $1\le s\le\infty$ set
\[
 \|f\|_{L^s(W)}=\|Wf\|_{L^s((0,\infty);\C^d)}.
\]
The Hardy operator $T$ is defined for $\C^d$-valued measurable functions $f$ by
$$Tf(x)=\int_0^xf(t)\,dt,\quad x\in(0,\infty).$$
All integrals use Lebesgue measure. Fix $1\le p,q\le\infty$, and let $1/p+1/p'=1$, with $1/\infty=0$. Put $A=U^{-1}$ and
\[
 k(x,y)=\|V(y)A(x)\|_{\op}=\|U^{-1}(x)V(y)\|_{\op}.
\]
Taking adjoints reverses the two self-adjoint factors and preserves the operator norm. Indeed, $\|M\|_{\op}=\sup_{|z|=|w|=1}|w^*Mz|=\|M^*\|_{\op}$.

For $r>0$ define $K_r(y)=\|k(\cdot,y)\|_{L^{p'}(0,r)}$. Our two-exponent characteristic is
\begin{equation}\label{characteristic}
 [U,V]_{p,q}=\sup_{r>0}\|K_r\|_{L^q(r,\infty)}.
\end{equation}
For $1<p\le\infty$ and $1\le q<\infty$ this means
\[
 [U,V]_{p,q}=\sup_{r>0}\left(\int_r^\infty
 \left(\int_0^r k(x,y)^{p'}\,dx\right)^{q/p'}dy\right)^{1/q}.
\]
The endpoint conventions are
\begin{align*}
 [U,V]_{1,q}&=\sup_{r>0}\left\|\esssup_{0<x<r} k(x,\cdot)\right\|_{L^q(r,\infty)},\\
 [U,V]_{p,\infty}&=\sup_{r>0}\esssup_{y>r}\|k(\cdot,y)\|_{L^{p'}(0,r)}.
\end{align*}
They agree at $(1,\infty)$. Measurability of the inner essential supremum follows since its superlevel set at height $s$ is the set of $y$ for which $\int_0^r\ind_{\{k(x,y)>s\}}dx>0$.

Define the conjugated operator and the associated positive scalar operator by
\[
 Hg(y)=V(y)\int_0^y A(x)g(x)\,dx,\qquad
 \mathcal Kh(y)=\int_0^y k(x,y)h(x)\,dx\quad(h\ge0).
\]
Multiplication by $U$ is an isometric bijection from $L^p(U)$ onto $L^p$, with inverse $g\mapsto Ag$. Multiplication by $V$ gives the corresponding identification at exponent $q$. Thus $Hg=VTf$ when $g=Uf$, and $|Hg|\le\mathcal K(|g|)$ by the integral triangle inequality. Initially we can test these formulas on bounded $g$ supported on bounded sets away from zero where $A$ is bounded. Lemma~\ref{integrability} below justifies the integral for every input once the characteristic is finite.

\begin{theorem}\label{main}
For matrix weights $U,V$ and $1\le p\le q\le\infty$,
\[
 T:L^p(U)\longrightarrow L^q(V)\text{ is bounded}
 \quad\Longleftrightarrow\quad [U,V]_{p,q}<\infty.
\]
Write $N_{p,q}=\|T:L^p(U)\to L^q(V)\|$ and $C_d=\frac52(3^d-1)-d$. When the characteristic is finite,
\begin{equation}\label{bounds}
 \frac1d[U,V]_{p,q}\le N_{p,q}\le\|\mathcal K\|_{p\to q}
 \le\begin{cases}
 [U,V]_{p,q},&p=1\text{ or }q=\infty,\\
 C_d[U,V]_{p,q},&1<p\le q<\infty.
 \end{cases}
\end{equation}
\end{theorem}

For $p=q=2$ we compare the norm of $H$ with two quantities. The first is the characteristic in \eqref{characteristic}, and the second measures the largest operator norm across a single cut. Write
\[
 B_2=[U,V]_{2,2},\qquad N_2=N_{2,2},\qquad
 M_2=\sup_{r>0}\|S_r\|_{2\to2},
\]
where $S_r=\ind_{(r,\infty)}H\ind_{(0,r)}$, so that
\[
 S_rg(y)=\ind_{(r,\infty)}(y)V(y)\int_0^r A(x)g(x)\,dx.
\]
\begin{theorem}\label{optimal}
Let $d\ge1$ and let $U,V$ be $d\times d$ matrix weights with $B_2<\infty$. Then
\begin{equation}\label{best}
 \frac{B_2}{\sqrt d}\le N_2\le 2\sqrt d\,B_2.
\end{equation}
In terms of the restrictions $S_r$, one has
\begin{equation}\label{sharp2}
 M_2\le N_2\le 2dM_2,\qquad M_2\le B_2\le\sqrt d\,M_2.
\end{equation}
Every constant in \eqref{best} and \eqref{sharp2} is optimal for each fixed $d$. More precisely, over all such pairs with $0<B_2<\infty$,
\[
 \inf\frac{N_2}{B_2}=\frac1{\sqrt d},\quad
 \sup\frac{N_2}{B_2}=2\sqrt d,\quad
 \inf\frac{N_2}{M_2}=1,\quad \sup\frac{N_2}{M_2}=2d,
\]
\[
 \inf\frac{B_2}{M_2}=1,\qquad \sup\frac{B_2}{M_2}=\sqrt d.
\]
\end{theorem}

For $1\le q<p\le\infty$ define $r$ by
\[
 \frac1r=\frac1q-\frac1p,\qquad
 r=\begin{cases}pq/(p-q),&p<\infty,\\q,&p=\infty.\end{cases}
\]
Here $q<\infty$, $p>1$, $1\le p'<\infty$ and $q\le r<\infty$. For $I=(a,b)$ with $0<a<b<\infty$ put
\begin{align*}
 b_{p,q}(I,t)&=\left(\int_t^b\left(\int_a^t k(x,y)^{p'}\,dx\right)^{q/p'}dy\right)^{1/q},\\
 \mathcal B_{p,q}(I)&=\sup_{a<t<b} b_{p,q}(I,t).
\end{align*}
In particular $p'=1$ at $p=\infty$. Define
\begin{equation}\label{disjoint-characteristic}
 \mathfrak B_{p,q}(U,V)=\sup_{\mathcal I}
 \left(\sum_{I\in\mathcal I}\mathcal B_{p,q}(I)^r\right)^{1/r},
\end{equation}
where $\mathcal I$ runs over all finite families of pairwise disjoint open intervals as above. Adjacent intervals may share an endpoint. Each cut can be chosen independently of the other cuts.

\begin{theorem}\label{large-to-small}
For matrix weights $U,V$ and $1\le q<p\le\infty$,
\[
 T:L^p(U)\longrightarrow L^q(V)\text{ is bounded}
 \quad\Longleftrightarrow\quad \mathfrak B_{p,q}(U,V)<\infty.
\]
With $N_{p,q}=\|T:L^p(U)\to L^q(V)\|$ one has, when finite,
\begin{equation}\label{large-small-bounds}
 \frac1d\mathfrak B_{p,q}(U,V)\le N_{p,q}
 \le D_d\mathfrak B_{p,q}(U,V),\qquad D_d=2(9^d-1).
\end{equation}
The upper constant is independent of the exponents. We make no claim of sharpness here.
\end{theorem}

Sections~\ref{necessity}--\ref{induction} prove Theorem~\ref{main}. Section~\ref{energy} proves Theorem~\ref{optimal}, including sharpness for positive definite weights. Section~\ref{large-small} proves Theorem~\ref{large-to-small} and explains why the single-cut condition alone fails in this range.

For $p=q>1$, \eqref{characteristic} agrees with the one-exponent notation $[U,V]_p$. At $p=1$ it is useful to distinguish the alternate order
\begin{equation}\label{alternate}
 B^{\rm col}_{1,q}=\sup_{r>0}\esssup_{0<x<r}\|k(x,\cdot)\|_{L^q(r,\infty)}.
\end{equation}
The original diagonal endpoint $[U,V]_1$ is $B^{\rm col}_{1,1}$. Sections~\ref{necessity} and~\ref{endpoints} show that
\[
 d^{-1}[U,V]_{1,q}\le N_{1,q}\le B^{\rm col}_{1,q}\le[U,V]_{1,q}.
\]
Thus both conventions give the same finiteness criterion, even though the two orders of taking norms need not give the same number.

\section{Finite rank and necessity}\label{necessity}
\begin{lemma}\label{rank}
Let $X,Y$ be measurable subsets of the line of finite measure. Suppose that a bounded measurable matrix kernel $K(y,x)$ defines an operator
\[
 Sg(y)=\int_X K(y,x)g(x)\,dx
\]
of rank $m$ from $L^p(X;\C^d)$ to $L^q(Y;\C^d)$. Then
\begin{equation}\label{rankbound}
 \left\|\,\|\|K(y,x)\|_{\op}\|_{L^{p'}_x(X)}\right\|_{L^q_y(Y)}
 \le m\|S\|_{p\to q}.
\end{equation}
\end{lemma}
\begin{proof}
\emph{Step 1. Coordinates on the range.}
Equip $\mathcal E=\operatorname{ran}S$ with its $L^q(Y)$ norm. If $m>0$, fix linear coordinates on $\mathcal E$ and maximize the absolute determinant of $m$ columns from its closed unit ball. The maximum exists by compactness and is positive because a basis can be scaled into the ball. Write $h_1,\ldots,h_m$ for maximizing columns. Each has norm one, since otherwise rescaling increases the determinant. If $\lambda_j$ is the $j$th coordinate functional in this basis, replacing column $j$ by a unit vector $h$ multiplies the determinant by $\lambda_j(h)$. Thus $\|\lambda_j\|\le1$, and equality follows from $\lambda_j(h_j)=1$. This constructs an Auerbach basis and gives
\[
 Sg=\sum_{j=1}^m h_j(\lambda_j S)(g),\qquad
 \|\lambda_j S\|\le\|S\|_{p\to q}.
\]
For $m=0$ the sum is empty and Step 3 below applies directly.

\emph{Step 2. Representing the input functionals.}
For $p<\infty$, vector-valued $L^p$ duality yields
\[
 (\lambda_j S)(g)=\int_X k_j(x)^*g(x)\,dx,\qquad
 \|k_j\|_{p'}=\|\lambda_j S\|\le\|S\|_{p\to q}.
\]
To see the norm equality, H\"older gives one inequality. For $1<p<\infty$ test with $|k_j|^{p'-2}k_j$, set equal to zero on the zero set. Its $p$th power of the norm is $\int_X|k_j|^{p'}$. For $p=1$ test with the direction $k_j/|k_j|$ on a positive-measure set where $|k_j|$ approaches its essential supremum, divided by the measure of that set. The zero functional requires no test.

Suppose $p=\infty$, allowing any $1\le q\le\infty$. Although general functionals on $L^\infty$ need not have $L^1$ densities, every member of $\mathcal E$ has a bounded representative because $K$ is bounded and $X$ has finite measure. Restrictions of integration against $L^1(Y;\C^d)$ therefore define linear functionals on $\mathcal E$, continuous in its $L^q$ norm by finite dimensionality. They span its dual. Otherwise there would be a nonzero $h\in\mathcal E$ annihilated by all such functionals, contradicting $h\in L^1(Y;\C^d)$ and $\int_Y|h|^2>0$. Choose $\phi_j\in L^1(Y;\C^d)$ representing $\lambda_j$ on $\mathcal E$. Because
\[
 \int_Y\int_X |\phi_j(y)|\|K(y,x)\|_{\op}|g(x)|\,dx\,dy
 \le |X|\|K\|_\infty\|\phi_j\|_1\|g\|_\infty,
\]
Fubini gives the same representation with $k_j(x)=\int_Y K(y,x)^*\phi_j(y)\,dy$. This density is integrable. Testing with $g=k_j/|k_j|$ where nonzero and zero elsewhere gives $\|k_j\|_1=\|\lambda_j S\|\le\|S\|_{\infty\to q}$.

\emph{Step 3. Kernel identification and the two norms.}
The difference $K(y,x)-\sum_j h_j(y)k_j(x)^*$ defines the zero operator. Test it against $\ind_{X\cap(-\infty,t]}e_i$ for rational $t$ and against $\ind_X e_i$ for each coordinate vector. Outside a single null subset of $Y$, the resulting integrals vanish simultaneously. For each such $y$, every entry of the difference is integrable in $x$ and defines a finite complex measure vanishing on this generating family. Uniqueness of measures gives zero density almost everywhere in $x$. Fubini then gives equality of the kernels almost everywhere on the product.

Since $\|uv^*\|_{\op}=|u||v|$ by Cauchy--Schwarz and testing on $v/|v|$ for $v\ne0$, we obtain
\[
 \|K(y,x)\|_{\op}\le\sum_j |h_j(y)||k_j(x)|.
\]
The triangle inequality in $L^{p'}(X)$ bounds the inner norm by $\sum_j|h_j(y)|\|k_j\|_{p'}$. The triangle inequality in $L^q(Y)$ now gives $\sum_j\|h_j\|_q\|k_j\|_{p'}\le m\|S\|_{p\to q}$. Both steps also hold for essential suprema.
\end{proof}

\subsection{Restriction to a rectangle}
For $n\ge2$ set
\begin{equation}\label{exhaustion}
 \Omega_n=\{t\in(1/n,n):\|A(t)\|_{\op}\le n,\ \|V(t)\|_{\op}\le n\}.
\end{equation}
These sets increase to the entire half-line up to a null set because the matrix norms are finite almost everywhere. Fix $r>0$, and let $X_n=\Omega_n\cap(0,r)$, $Y_n=\Omega_n\cap(r,\infty)$. The restricted map
\[
 S_{r,n}g(y)=\ind_{Y_n}(y)V(y)\int_{X_n} A(x)g(x)\,dx
\]
factors through $\C^d$ and has rank at most $d$. Its kernel is bounded by $n^2$. Extend $g$ by zero off $X_n$. For $y\in Y_n$ every input point satisfies $x<r<y$, so $S_{r,n}g=\ind_{Y_n}Hg$. Extension by zero preserves the input norm and restriction cannot increase the output norm. Thus boundedness of $H$ gives $\|S_{r,n}\|_{p\to q}\le N_{p,q}$.

Lemma~\ref{rank} bounds the mixed norm of $\ind_{X_n}(x)\ind_{Y_n}(y)k(x,y)$ by $dN_{p,q}$. For increasing nonnegative functions, each finite-exponent norm converges to the norm of the limit by monotone convergence. This also holds for the essential supremum, since a common almost everywhere upper bound on a countable sequence bounds its limit off a countable union of null sets. Apply this fact first in $x$ and then in $y$. We obtain $\|K_r\|_{L^q(r,\infty)}\le dN_{p,q}$. Taking the supremum over $r$ proves necessity.

\begin{lemma}\label{integrability}
If $[U,V]_{p,q}<\infty$, then $\|A(\cdot)\|_{\op}\in L^{p'}(0,r)$ for each $r>0$. Thus $Ag$ is absolutely integrable on $(0,r)$ for every $g\in L^p$.
\end{lemma}
\begin{proof}
For a Hermitian matrix $Q$, $\lambda_{\min}(Q)$ denotes its smallest eigenvalue. By the spectral theorem it equals $\min_{|z|=1}z^*Qz$. The minimum equals the infimum over a countable dense subset of the unit sphere by continuity in $z$. Hence $y\mapsto\lambda_{\min}(V(y))$ is measurable. The sets
\[
 E_m=\{y\in(r,r+1):\lambda_{\min}(V(y))\ge1/m\}
\]
cover $(r,r+1)$ up to a null set by positive definiteness. At least one, say $E=E_m$, has positive measure. Put $c=1/m$. In a unitary eigenbasis of $V(y)$, for $y\in E$ and coordinates $w_i$ of $z$, we have
\[
 |V(y)z|^2=\sum_i\lambda_i(V(y))^2|w_i|^2\ge c^2\sum_i|w_i|^2=c^2|z|^2.
\]
Apply this to $z=A(x)e$ and take the supremum over $|e|=1$. Then $k(x,y)\ge c\|A(x)\|_{\op}$ on $(0,r)\times E$. Taking the $L^{p'}$ norm in $x$ and restricting the outer norm to $E$ gives
\[
 [U,V]_{p,q}\ge c|E|^{1/q}\big\|\|A(\cdot)\|_{\op}\big\|_{L^{p'}(0,r)},
\]
where $|E|^{1/\infty}=1$. H\"older, including its endpoint versions, now gives
\[
 \int_0^r|A(x)g(x)|dx\le\big\|\|A(\cdot)\|_{\op}\big\|_{L^{p'}(0,r)}\|g\|_{L^p(0,r)}<\infty.
\]
\end{proof}

\section{Endpoint estimates}\label{endpoints}
\subsection{Input exponent one}
For $r>0$, $k(x,y)\le K_r(y)$ for almost every pair $x<r<y$ when $p=1$. Fubini gives the inequality for almost every $x<r$ and almost every $y>r$ for each such $x$. Taking the $L^q$ norm in $y$ first proves $B^{\rm col}_{1,q}\le[U,V]_{1,q}$.

For $1\le q<\infty$ suppose only $B^{\rm col}_{1,q}<\infty$. For each positive rational $r$, remove the exceptional null set of $x<r$ in \eqref{alternate}. Outside their countable union, choose rationals $r_j\downarrow x$ with $r_j>x$. Since $(r_j,\infty)$ increases to $(x,\infty)$,
\[
 \|\ind_{(x,\infty)} k(x,\cdot)\|_q
 =\lim_j\|k(x,\cdot)\|_{L^q(r_j,\infty)}\le B^{\rm col}_{1,q}.
\]
For $h\ge0$, Minkowski's integral inequality yields
\begin{align*}
 \|\mathcal Kh\|_q
 &=\left\|\int_0^\infty \ind_{\{x<y\}}k(x,y)h(x)\,dx\right\|_{L^q_y}\\
 &\le\int_0^\infty h(x)\|\ind_{(x,\infty)} k(x,\cdot)\|_q\,dx
 \le B^{\rm col}_{1,q}\|h\|_1.
\end{align*}
For $q=1$ this is Tonelli's theorem. The same lower bound on $(0,r)\times E$ as in Lemma~\ref{integrability} gives $B^{\rm col}_{1,q}\ge c|E|^{1/q}\esssup_{0<x<r}\|A(x)\|_{\op}$, so the vector integral also exists under this alternate condition. Necessity now gives $[U,V]_{1,q}\le d B^{\rm col}_{1,q}$. This proof does not move a supremum over $r$ inside a finite $L^q$ norm.

\subsection{Output exponent infinity}
For every positive rational $r$, $K_r(y)\le[U,V]_{p,\infty}$ outside a null subset of $(r,\infty)$. Discard their countable union. For any remaining $y$, take rationals $r_j\uparrow y$ from below. Increasing convergence of the $L^{p'}$ norms, including $p'=\infty$, gives
\[
 \|k(\cdot,y)\|_{L^{p'}(0,y)}=\lim_j K_{r_j}(y)\le[U,V]_{p,\infty}.
\]
Thus $\mathcal Kh(y)\le\|k(\cdot,y)\|_{L^{p'}(0,y)}\|h\|_{L^p(0,y)}\le[U,V]_{p,\infty}\|h\|_p$ by H\"older. Take the essential supremum in $y$. At $(1,\infty)$ the two iterated essential suprema on a rectangle equal its product essential supremum by Fubini, so $B^{\rm col}_{1,\infty}=[U,V]_{1,\infty}$. This completes both endpoint arguments.

\section{Sufficiency for \texorpdfstring{$1<p\le q<\infty$}{finite interior exponents}}\label{induction}
We use cumulative norms to compare contributions from different intervals. The comparison of local norms in the Fock projection argument of Chen and Wang \cite[Lemmas 3.5--3.6]{CW} motivates this approach. Here the Hardy kernel has no Gaussian decay. Instead, we select intervals on which the slowest growth of a cumulative norm determines both the decay between intervals and a direction that we can remove inside each interval.

\subsection{A positive kernel estimate on a finite interval}
Let $E,F$ be finite-dimensional complex Hilbert spaces and $m=\dim E$. On a finite interval $(a,b)$ let $A(x):F\to E$ and $D(y):E\to F$ be bounded measurable operator functions. Assume that $A(x)$ is onto almost everywhere. Set $k(x,y)=\|D(y)A(x)\|_{\op}$ on the entire square. For a scalar kernel $u$ define
\[
 \mathcal M(u;X,Y)=\left(\int_Y\left(\int_X|u(x,y)|^{p'}dx\right)^{q/p'}dy\right)^{1/q}.
\]
Write $B=\mathcal B_{p,q}(A,D;(a,b))=\sup_{a<r<b}\mathcal M(k;(a,r),(r,b))$.

\begin{proposition}\label{kernel-induction}
If $1<p\le q<\infty$, then for every nonnegative $f\in L^p(a,b)$,
\begin{equation}\label{finitepq}
 \|\mathcal K f\|_{L^q(a,b)}\le C_m B\|f\|_{L^p(a,b)},\qquad
 \mathcal K f(y)=\int_a^y k(x,y)f(x)\,dx,
\end{equation}
where $C_0=0$ and $C_m=2m+2+3C_{m-1}$. The bound is independent of $\dim F$, the interval and the exponents.
\end{proposition}
\begin{proof}
We induct on $m$. If $m=0$ the kernel is zero. Suppose $m\ge1$ and the result holds for every intermediate space of dimension $m-1$.

\emph{Step 1. Cumulative norms and their comparison.}
For $a<t\le b$ put
\[
 \rho_t(\xi)=\left(\int_a^t|A(x)^*\xi|^{p'}dx\right)^{1/p'},\quad
 \rho_t^*(z)=\sup_{\xi\ne0}\frac{|\xi^*z|}{\rho_t(\xi)},\quad
 K_t(y)=\|k(\cdot,y)\|_{L^{p'}(a,t)}.
\]
Surjectivity of $A(x)$ implies injectivity of $A(x)^*$ almost everywhere. Thus $\rho_t$ is positive on nonzero vectors. Homogeneity and Minkowski's inequality make it a norm. It increases with $t$ and satisfies $\|K_t\|_{L^q(t,b)}\le B$ for $t<b$. For any $\eta\in F$,
\[
 \rho_t(D(y)^*\eta)=\left(\int_a^t|(D(y)A(x))^*\eta|^{p'}dx\right)^{1/p'}
 \le K_t(y)|\eta|.
\]
The dual norm inequality applied to $|\eta^*D(y)z|$, followed by the supremum over unit $\eta$, gives
\begin{equation}\label{dualk}
 |D(y)z|\le K_t(y)\rho_t^*(z).
\end{equation}
Suppose $\rho_s\le L\rho_t$ on $E$. For each fixed $y$ choose an orthonormal basis $\eta_1,\ldots,\eta_l$ of $\operatorname{ran}D(y)$, where $l\le m$. For $|v|=1$,
\[
 |D(y)A(x)v|^2=\sum_{i=1}^l|\eta_i^*D(y)A(x)v|^2
 \le\sum_{i=1}^l|A(x)^*D(y)^*\eta_i|^2.
\]
Take the supremum over $v$, bound the square root of the sum of squares by the sum, and apply Minkowski in $x$. This gives
\begin{equation}\label{kgrowth}
 K_s(y)\le\sum_{i=1}^l\rho_s(D(y)^*\eta_i)
 \le L\sum_{i=1}^l\rho_t(D(y)^*\eta_i)\le m L K_t(y).
\end{equation}
This pointwise argument requires no measurable choice of bases. When $D(y)=0$ both sides vanish.

\emph{Step 2. Selecting the intervals.}
Fix $a<c<b$ and initially assume $f=0$ on $(a,c)$. Start with $t_0=c$. Given $t_j<b$, define
\[
 \gamma_j(t)=\min_{\rho_{t_j}(\xi)=1}\rho_t(\xi),\qquad t_j\le t\le b.
\]
The sphere in the minimum is compact by finite dimensionality. The reverse triangle inequality in $L^{p'}$ gives
\[
 |\rho_t(\xi)-\rho_s(\xi)|\le\|A\|_\infty|t-s|^{1/p'}|\xi|.
\]
On this sphere the estimate is uniform in $\xi$, so the minimum is continuous in $t$. It is nondecreasing and starts at one. If $\gamma_j(b)\ge2$, take the first point at which it equals two. Otherwise take $t_{j+1}=b$. In the former case denote the selected point by $t_{j+1}$ as well. Stop whenever $t_{j+1}=b$.

Every step ending strictly before $b$ gives $\rho_{t_{j+1}}\ge2\rho_{t_j}$ in every direction by homogeneity. Infinitely many steps would force $\rho_b(\xi)\ge2^j\rho_c(\xi)$ for arbitrarily large $j$ and fixed $\xi\ne0$, which is impossible. Write $t_J=b$ and $I_j=(t_j,t_{j+1})$, $0\le j<J$. Iterating only steps ending before $b$ yields
\begin{equation}\label{doubling}
 \rho_{t_{i+1}}\le2^{-(j-i-1)}\rho_{t_j},\qquad 0\le i<j<J.
\end{equation}
At each step, including the last, a minimizer at $t_{j+1}$ gives a vector $\xi_j$ satisfying
\begin{equation}\label{slow}
 \rho_{t_j}(\xi_j)=1,\qquad \rho_{t_{j+1}}(\xi_j)\le2.
\end{equation}

\emph{Step 3. Contributions from earlier intervals.}
Put $f_i=\|f\|_{L^p(I_i)}$ and extend this finite sequence by zero to $\mathbb Z$. On $I_j$ write $\mathcal Kf=H_{\rm far}f+H_{\rm loc}f$, with integrals over $(c,t_j)$ and $(t_j,y)$ respectively. Both terms are zero below $c$. H\"older, \eqref{kgrowth} and \eqref{doubling} imply
\begin{align*}
 H_{\rm far}f(y)&=\sum_{i<j}\int_{I_i} k(x,y)f(x)dx\\
 &\le\sum_{i<j}K_{t_{i+1}}(y)f_i
 \le mK_{t_j}(y)\sum_{i<j}2^{-(j-i-1)}f_i.
\end{align*}
Set $a_l=2^{-(l-1)}$ for $l\ge1$ and $a_l=0$ otherwise. Taking the $L^q(I_j)$ norm gives at most $mB(a*f)_j$, where the convolution acts on the sequence $(f_i)$. For any sequence $u$, $p\le q$ implies $\|u\|_{\ell^q}\le\|u\|_{\ell^p}$, since after normalization to $\ell^p$ norm one every entry has modulus at most one. Thus disjointness of the intervals and discrete Young's inequality give
\begin{align*}
 \|H_{\rm far}f\|_q&\le mB\|a*(f_i)\|_{\ell^q}
 \le mB\|a*(f_i)\|_{\ell^p}\\
 &\le mB\|a\|_{\ell^1}\|(f_i)\|_{\ell^p}=2mB\|f\|_p.
\end{align*}
Here Young's inequality follows by summing shifted copies of $(f_i)$ with coefficients $a_l$, whose sum is two.

\emph{Step 4. A rank-one estimate on a full square.}
By Hahn--Banach, the norm-one functional $\alpha\xi_j\mapsto\alpha$ for the norm $\rho_{t_j}$ extends to $E$ with the same norm. Represent it as $\xi\mapsto z_j^*\xi$. Then $\rho_{t_j}^*(z_j)=1$ and $\xi_j^*z_j=1$. Put
\[
 P_j=z_j\xi_j^*,\qquad Q_j=I-P_j.
\]
We have $P_j^2=P_j$ and $\xi_j^*Q_j=0$. Conversely $Q_jv=v$ for $\xi_j^*v=0$, so $\operatorname{ran}Q_j=\ker\xi_j^*$ has dimension $m-1$. Orthogonality of this projection is unnecessary.

For $x,y\in I_j$ set $u_j(x,y)=\|D(y)P_jA(x)\|_{\op}$. The rank-one norm formula gives $u_j(x,y)=|D(y)z_j|\,|A(x)^*\xi_j|$. By \eqref{dualk}, $|D(y)z_j|\le K_{t_j}(y)$, and by \eqref{slow}, $\||A(\cdot)^*\xi_j|\|_{L^{p'}(I_j)}\le2$. Hence
\begin{equation}\label{fullsquare}
 \mathcal M(u_j;I_j,I_j)
 =\||D(\cdot)z_j|\|_{L^q(I_j)}\,\||A(\cdot)^*\xi_j|\|_{L^{p'}(I_j)}\le2B.
\end{equation}
In particular H\"older in $x$ bounds the $L^q(I_j)$ norm of $\int_{t_j}^y u_j(x,y)f(x)dx$ by $2B f_j$. The full square estimate also controls every smaller rectangle inside $I_j$.

\emph{Step 5. Reduction of the intermediate dimension.}
Give $E_j=\operatorname{ran}Q_j$ the inherited Hilbert norm. Define $A_j(x)=Q_j A(x):F\to E_j$ and $D_j(y)=D(y)|_{E_j}:E_j\to F$. They are bounded measurable functions on $I_j$. The map $A_j(x)$ is onto almost everywhere because $A(x)$ is onto $E$ and $Q_j$ maps $E$ onto $E_j$. With $v_j(x,y)=\|D_j(y)A_j(x)\|_{\op}$, the identity $Q_j=I-P_j$ gives both $v_j\le k+u_j$ and $k\le u_j+v_j$.

For $r\in I_j$ let $X=(t_j,r)$ and $Y=(r,t_{j+1})$. The triangle inequality first in $L^{p'}(X)$ and then in $L^q(Y)$ gives
\begin{align*}
 \mathcal M(v_j;X,Y)&\le\mathcal M(k;X,Y)+\mathcal M(u_j;X,Y)\\
 &\le\mathcal M(k;(a,r),(r,b))+\mathcal M(u_j;I_j,I_j)\le3B.
\end{align*}
Taking the supremum over $r$ yields $\mathcal B_{p,q}(A_j,D_j;I_j)\le3B$. This uses \eqref{fullsquare} directly and incurs no factor involving $\|Q_j\|_{\op}$. Apply the induction hypothesis in dimension $m-1$ to $v_j$, and add the rank-one contribution. Since $k\le u_j+v_j$,
\[
 \|H_{\rm loc}f\|_{L^q(I_j)}\le(2+3C_{m-1})B f_j.
\]
Disjointness and the sequence embedding used in Step 3 now give
\[
 \|H_{\rm loc}f\|_q\le(2+3C_{m-1})B\|(f_j)\|_{\ell^q}
 \le(2+3C_{m-1})B\|f\|_p.
\]
Adding the two contributions proves \eqref{finitepq} with $C_m=2m+2+3C_{m-1}$. Substitution in this recurrence and $C_0=0$ give $C_m=\frac52(3^m-1)-m$.

The estimate is uniform in $c$. For arbitrary $f\ge0$ take $c_n\downarrow a$ and apply it to $f\ind_{(c_n,b)}$. These inputs and their positive kernel integrals increase to $f$ and $\mathcal Kf$, respectively. Monotone convergence of the $p$th and $q$th powers proves \eqref{finitepq} without the support restriction and completes the induction.
\end{proof}

\subsection{Passage to the half-line}
Assume $B=[U,V]_{p,q}<\infty$ and let $h\ge0$ belong to $L^p(0,\infty)$. On $J_n=(1/n,n)$ use the sets \eqref{exhaustion} and define
\[
 A_{n,\varepsilon}=\ind_{\Omega_n}U^{-1}+\varepsilon\ind_{J_n\setminus\Omega_n}I_d,
 \qquad D_n=\ind_{\Omega_n}V,\qquad \varepsilon>0.
\]
The two coefficients are bounded, and $A_{n,\varepsilon}$ is onto almost everywhere, including off $\Omega_n$. On $J_n\times J_n$ we have
\[
 \|D_n(y)A_{n,\varepsilon}(x)\|_{\op}
 \le\ind_{\Omega_n}(x)\ind_{\Omega_n}(y)k(x,y)+\varepsilon n.
\]
For a cut $r\in J_n$ the mixed norm of the error is $\varepsilon n(r-1/n)^{1/p'}(n-r)^{1/q}$. Consequently the characteristic on this interval is at most $B+\varepsilon n|J_n|^{1/p'+1/q}$. Apply Proposition~\ref{kernel-induction} to $h\ind_{\Omega_n}$. The added term in $A_{n,\varepsilon}$ vanishes on the input support, so the resulting output is independent of $\varepsilon$. Letting $\varepsilon\downarrow0$ for fixed $n$ gives
\[
 \left\|\ind_{\Omega_n}(y)\int_0^y k(x,y)\ind_{\Omega_n}(x)h(x)\,dx\right\|_q
 \le C_d B\|h\|_p.
\]
The expressions inside the norm increase almost everywhere to $\mathcal Kh$ because the kernel and input are nonnegative. Monotone convergence applied to their $q$th powers yields $\|\mathcal Kh\|_q\le C_dB\|h\|_p$.

Finally let $f\in L^p(U)$ and $g=Uf$. Lemma~\ref{integrability} ensures that $Ag=f$ is integrable on every prefix. Thus
\[
 \|Tf\|_{L^q(V)}=\|Hg\|_q\le\|\mathcal K(|g|)\|_q
 \le C_d[U,V]_{p,q}\|f\|_{L^p(U)}.
\]
This proves the remaining case of \eqref{bounds}. Together with Sections~\ref{necessity} and~\ref{endpoints}, this completes the proof of Theorem~\ref{main}.

\section{Sharp estimates for \texorpdfstring{$p=q=2$}{p=q=2}}\label{energy}
We first retain the trace in the energy estimate. Bounding this trace by the dimension times the largest eigenvalue gives the estimate in terms of $M_2$. Bounding it by the Euclidean norm of the eigenvalues instead, after a rank-one reduction, gives the sharper estimate in terms of $B_2$.

\subsection{A positive Sylvester equation}
We use the Loewner order on Hermitian matrices. Thus $Q\le R$ means $R-Q$ is positive semidefinite, or equivalently $z^*Qz\le z^*Rz$ for all $z$. By the spectral theorem this is equivalent to nonnegativity of all eigenvalues of $R-Q$. The notation $Q>0$ means $z^*Qz>0$ for every nonzero $z$. For example,
\[
 \begin{pmatrix}1&-1\\-1&1\end{pmatrix}\ge0,
 \qquad z^*\begin{pmatrix}1&-1\\-1&1\end{pmatrix}z=|z_1-z_2|^2,
\]
even though the off-diagonal entries are negative. This is a partial order. The matrices $\operatorname{diag}(1,0)$ and $\operatorname{diag}(0,1)$ are incomparable because their difference has eigenvalues of opposite signs.

Adding a common Hermitian matrix, multiplying by a nonnegative scalar and integrating preserve the order, as one sees by testing each quadratic form. Congruence by a compatible matrix $S$ preserves it as well, since
\[
 z^*S^*(R-Q)Sz=(Sz)^*(R-Q)(Sz)\ge0.
\]
One-sided multiplication and squaring need not preserve this order. We will use the next lemma in the form $z^*Rz\le2\tr(L)z^*Xz$ for each vector $z$.

\begin{lemma}\label{sylvester}
Let $L>0$ and $R\ge0$ be Hermitian matrices. The unique solution of $XL+LX=R$ is positive semidefinite and satisfies
\begin{equation}\label{tracebound}
 R\le2\tr(L)X.
\end{equation}
\end{lemma}
\begin{proof}
Let $\ell>0$ be the smallest eigenvalue of $L$. By the spectral theorem $\|e^{-sL}\|_{\op}\le e^{-s\ell}$, so
\[
 \|e^{-sL}Re^{-sL}\|_{\op}\le e^{-2s\ell}\|R\|_{\op}.
\]
Thus $X=\int_0^\infty e^{-sL}Re^{-sL}\,ds$ converges absolutely. Each integrand is positive semidefinite because its quadratic form at $z$ is $(e^{-sL}z)^*R(e^{-sL}z)\ge0$. Hence $X\ge0$. Moreover,
\[
 -\frac{d}{ds}(e^{-sL}Re^{-sL})
 =Le^{-sL}Re^{-sL}+e^{-sL}Re^{-sL}L.
\]
Integration from zero to infinity gives $LX+XL=R$, since the term at infinity vanishes by exponential decay. For uniqueness diagonalize $L=Q\operatorname{diag}(\ell_1,\ldots,\ell_d)Q^*$ with $Q$ unitary. The entries of any solution must satisfy
\[
 (\ell_i+\ell_j)(Q^*XQ)_{ij}=(Q^*RQ)_{ij}.
\]
Every coefficient $\ell_i+\ell_j$ is positive, so all entries are uniquely determined.

If $X>0$, put $Y=X^{-1/2}RX^{-1/2}$. Each eigenvalue of $Y$ is nonnegative and at most the sum of the eigenvalues. Hence $Y\le\tr(Y)I$. Cyclicity gives
\begin{align*}
 \tr(Y)&=\tr(X^{-1}R)\\
 &=\tr(X^{-1}XL)+\tr(X^{-1}LX)\\
 &=\tr(L)+\tr(XX^{-1}L)=2\tr(L).
\end{align*}
Congruence by $X^{1/2}$ proves \eqref{tracebound}. If $X$ is singular, set $X_\delta=X+\delta I>0$ and $R_\delta=R+2\delta L\ge0$. Then $X_\delta L+LX_\delta=R_\delta$, so
\[
 R+2\delta L\le2\tr(L)(X+\delta I).
\]
Apply both sides to the quadratic form at each $z$ and let $\delta\downarrow0$.
\end{proof}

\subsection{The quadratic energy estimate on a finite interval}
\begin{proposition}\label{finite}
Let $A,V$ be bounded measurable Hermitian positive semidefinite matrix functions on a finite interval $(a,b)$. Define
\[
 Hg(t)=V(t)\int_a^t A(s)g(s)\,ds,
\]
and let $S_t$ map inputs on $(a,t)$ to the restriction of $Hg$ to $(t,b)$, with $g$ extended by zero. Write $M=\sup_{a<t<b}\|S_t\|_{2\to2}$. Define
\[
 B(t)=\int_a^t A(s)^2\,ds,\qquad C(t)=\int_t^b V(s)^2\,ds,
\]
\[
 L(t)=(B(t)^{1/2}C(t)B(t)^{1/2})^{1/2},\qquad
 \tau=\sup_{a<t<b}\tr L(t).
\]
Then
\begin{equation}\label{traceenergy}
 \|H\|_{2\to2}\le2\tau\le 2dM.
\end{equation}
\end{proposition}
\begin{proof}
\emph{Step 1. The exact norm of a restriction.}
The matrices $B(t)$ and $C(t)$ are positive semidefinite because, for example, $z^*B(t)z=\int_a^t|A(s)z|^2ds\ge0$. They are Lipschitz continuous since the integrands are bounded, and $B'=A^2$, $C'=-V^2$ almost everywhere. For fixed $t$ introduce
\[
 J_tg=\int_a^t A(s)g(s)\,ds,\qquad O_tz=V(\cdot)z\quad\text{on }(t,b).
\]
The adjoints, obtained by substitution into the integral inner products, are
\[
 (J_t^*z)(s)=A(s)z,\qquad O_t^*h=\int_t^b V(s)h(s)\,ds.
\]
Consequently $J_tJ_t^*=B(t)$, $O_t^*O_t=C(t)$, and $S_t=O_tJ_t$. For any bounded Hilbert space operator $Q$, $\|Q\|^2=\|Q^*Q\|=\|QQ^*\|$. The first equality follows from $\|Qx\|^2=\langle Q^*Qx,x\rangle$ and the norm formula for a positive operator. Applying it to $Q^*$ gives the second. Therefore
\begin{align*}
 \|S_t\|^2&=\|J_t^*C(t)J_t\|=\|C(t)^{1/2}J_t\|^2\\
 &=\|C(t)^{1/2}B(t)C(t)^{1/2}\|.
\end{align*}
Apply the same identity to $Q=C(t)^{1/2}B(t)^{1/2}$ to conclude
\begin{equation}\label{crossnorm}
 \|S_t\|^2=\|B(t)^{1/2}C(t)B(t)^{1/2}\|_{\op}.
\end{equation}
This holds even for singular $B,C$. By continuity and $B(a)=0$, $C(b)=0$, the supremum over $[a,b]$ of the square root of the right side is $M$.

\emph{Step 2. Regularization and balancing.}
For $0<\varepsilon\le1$ set $B_\varepsilon=B+\varepsilon I$, $C_\varepsilon=C+\varepsilon I$, and
\[
 L_\varepsilon=(B_\varepsilon^{1/2}C_\varepsilon B_\varepsilon^{1/2})^{1/2},
 \qquad \tau_\varepsilon=\sup_{t\in[a,b]}\tr L_\varepsilon(t).
\]
The positive square-root map is continuous on positive semidefinite matrices. Indeed, approximate $s\mapsto\sqrt{s}$ uniformly by polynomials on a common bounded spectral interval and apply the spectral theorem. Polynomial evaluation is continuous in the matrix entries and the approximation error is uniform. Thus $(t,\varepsilon)\mapsto\tr L_\varepsilon(t)$ is continuous on the compact rectangle $[a,b]\times[0,1]$, including $\varepsilon=0$. Uniform continuity gives uniform convergence in $t$ as $\varepsilon\downarrow0$. Since $|\sup f-\sup h|\le\sup|f-h|$, we have $\tau_\varepsilon\to\tau$.

Fix $\varepsilon>0$ for the energy computation and put $P=B_\varepsilon^{-1/2}L_\varepsilon B_\varepsilon^{-1/2}$. This matrix is Hermitian positive definite by congruence. Direct multiplication yields
\begin{align*}
 PB_\varepsilon P
 &=B_\varepsilon^{-1/2}L_\varepsilon^2B_\varepsilon^{-1/2}\\
 &=B_\varepsilon^{-1/2}(B_\varepsilon^{1/2}C_\varepsilon B_\varepsilon^{1/2})B_\varepsilon^{-1/2}
 =C_\varepsilon.
\end{align*}
If $\widetilde P>0$ solves the same equation, then $(B_\varepsilon^{1/2}\widetilde P B_\varepsilon^{1/2})^2=B_\varepsilon^{1/2}C_\varepsilon B_\varepsilon^{1/2}$. Uniqueness of the positive square root gives $\widetilde P=P$.

We justify the regularity of $P$. On the real vector space of Hermitian matrices consider $\mathcal S(Q)=Q^2$. For any Hermitian direction $Z$ and real $h$,
\begin{align*}
 \mathcal S(Q+hZ)&=(Q+hZ)(Q+hZ)\\
 &=Q^2+h(QZ+ZQ)+h^2Z^2.
\end{align*}
Hence the difference quotient tends to $QZ+ZQ$. More generally,
\[
 \|\mathcal S(Q+Z)-\mathcal S(Q)-(QZ+ZQ)\|_{\op}
 =\|Z^2\|_{\op}\le\|Z\|_{\op}^2.
\]
Dividing by $\|Z\|_{\op}$ and letting $Z\to0$ proves Fr\'echet differentiability with $D\mathcal S(Q)[Z]=QZ+ZQ$. The two terms need to be kept in this order unless $Q$ commutes with $Z$.

For $Q>0$ write $Q=R\operatorname{diag}(\lambda_1,\ldots,\lambda_d)R^*$ with $R$ unitary and $\lambda_i>0$. If $\widetilde Z=R^*ZR$ and $\widetilde Y=R^*YR$, the equation $D\mathcal S(Q)[Z]=Y$ becomes
\[
 (\lambda_i+\lambda_j)\widetilde Z_{ij}=\widetilde Y_{ij},\qquad
 \widetilde Z_{ij}=\frac{\widetilde Y_{ij}}{\lambda_i+\lambda_j}.
\]
The denominators are positive, and Hermitian $Y$ gives Hermitian $Z$. The derivative is invertible, so the finite-dimensional inverse function theorem shows that the local inverse of $\mathcal S$ is smooth. On the positive definite cone that inverse is the positive square root. Inversion is also smooth by the adjugate formula. For fixed $\varepsilon$, the relevant matrix curves have compact images inside this cone, so these maps have bounded derivatives near the images. Their compositions with the Lipschitz curves above are absolutely continuous. The product and chain rules are therefore valid almost everywhere.

\emph{Step 3. The differential matrix inequality.}
Write $E=A^2$ and $D=V^2$. Since $B_\varepsilon'=E$ and $C_\varepsilon'=-D$, differentiating $PB_\varepsilon P=C_\varepsilon$ gives
\[
 P'B_\varepsilon P+PEP+PB_\varepsilon P'=-D.
\]
At points of differentiability $P'$ is Hermitian. Define
\[
 L=B_\varepsilon^{1/2}PB_\varepsilon^{1/2}=L_\varepsilon,
 \qquad X=-B_\varepsilon^{1/2}P'B_\varepsilon^{1/2},
\]
\[
 R=B_\varepsilon^{1/2}(D+PEP)B_\varepsilon^{1/2}\ge0.
\]
Here $D\ge0$ and $z^*PEPz=|APz|^2\ge0$. Multiplying out gives
\[
 XL+LX=-B_\varepsilon^{1/2}(P'B_\varepsilon P+PB_\varepsilon P')B_\varepsilon^{1/2}=R.
\]
Lemma~\ref{sylvester} implies $X\ge0$ and $R\le2\tr(L)X$. Since $\tr(L)\le\tau_\varepsilon$ and $X\ge0$, it follows that $R\le2\tau_\varepsilon X$. Congruence by $B_\varepsilon^{-1/2}$ yields
\begin{equation}\label{energyorder}
 D+PEP\le2\tau_\varepsilon(-P'),\qquad -P'\ge0.
\end{equation}

\emph{Step 4. Integration of the matrix inequality.}
Fix $g\in L^2((a,b);\C^d)$. Define $F$ by the integral below and apply Cauchy--Schwarz to obtain the uniform bound
\[
 F(t)=\int_a^t A(s)g(s)\,ds,\qquad \sup_{[a,b]}|F|\le\sqrt{b-a}\,\|A\|_\infty\|g\|_2.
\]
The function $F$ is absolutely continuous, $F(a)=0$, and $F'=Ag$ almost everywhere. Set
\[
 I=\int_a^b F^*DF\,dt=\|Hg\|_2^2,\qquad
 J=\int_a^b F^*PEPF\,dt=\int_a^b|APF|^2\,dt.
\]
The last equality uses $(AP)^*=PA$. Both integrals are finite since $A,V,P,F$ are bounded for fixed $\varepsilon$. Also $F^*P'F$ is integrable because $P'$ is integrable. Testing \eqref{energyorder} at $F(t)$ and integrating gives
\[
 I+J\le2\tau_\varepsilon\int_a^b F^*(-P')F\,dt.
\]
The absolutely continuous scalar function $F^*PF$ satisfies
\[
 (F^*PF)'=(F')^*PF+F^*P'F+F^*PF'=F^*P'F+2\operatorname{Re}(F^*PF').
\]
Consequently
\begin{align*}
 \int_a^b F^*(-P')F\,dt
 &=-[F^*PF]_a^b+2\operatorname{Re}\int_a^b F^*PF'\,dt\\
 &\le2\left|\int_a^b F^*PAg\,dt\right|\\
 &=2\left|\int_a^b(APF)^*g\,dt\right|\le2\sqrt J\,\|g\|_2.
\end{align*}
The term at $a$ vanishes, the term at $b$ is nonpositive, and the last step is Cauchy--Schwarz. Thus $I+J\le4\tau_\varepsilon\sqrt J\,\|g\|_2$. Completing the square yields
\[
 I\le4\tau_\varepsilon^2\|g\|_2^2
 -(\sqrt J-2\tau_\varepsilon\|g\|_2)^2
 \le4\tau_\varepsilon^2\|g\|_2^2.
\]
The quantity $I$ is independent of $\varepsilon$, and no limit for $P$ or $J$ is required. Let $\varepsilon\downarrow0$ and use $\tau_\varepsilon\to\tau$. Taking square roots and the supremum over unit inputs gives $\|H\|\le2\tau$. By \eqref{crossnorm}, $\|L(t)\|_{\op}=\|S_t\|$. Since the trace is the sum of at most $d$ nonnegative eigenvalues, $\tr L(t)\le d\|S_t\|\le dM$. Taking the supremum proves \eqref{traceenergy}.
\end{proof}

\subsection{The trace bound and reduction to scalar kernels}
For the coefficients of Proposition~\ref{finite}, put
\[
 \mathfrak b(A,V)=\sup_{a<t<b}\left(\int_t^b\int_a^t
 \|V(y)A(x)\|_{\op}^2\,dx\,dy\right)^{1/2}.
\]
We write $\|K\|_{\HS}^2=\tr(K^*K)$ for a matrix. Cauchy--Schwarz on the eigenvalues of $L(t)$ gives
\begin{align*}
 (\tr L(t))^2&\le d\tr(L(t)^2)=d\tr(B(t)C(t))\\
 &=d\int_t^b\int_a^t\tr\big(A(x)V(y)^2A(x)\big)\,dx\,dy\\
 &=d\int_t^b\int_a^t\|V(y)A(x)\|_{\HS}^2\,dx\,dy.
\end{align*}
The second line uses Fubini for bounded coefficients and cyclicity of the trace. Thus \eqref{traceenergy} yields
\begin{equation}\label{hsenergy}
 \|H\|_{2\to2}\le 2\sqrt d\sup_{a<t<b}
 \left(\int_t^b\int_a^t\|V(y)A(x)\|_{\HS}^2\,dx\,dy\right)^{1/2}.
\end{equation}
Direct comparison of the Hilbert--Schmidt and operator norms here could cost another factor $\sqrt d$. The next argument avoids that loss by choosing one direction at each input and output point.

\begin{proposition}\label{reduction}
Under the hypotheses of Proposition~\ref{finite},
\[
 \|H\|_{2\to2}\le 2\sqrt d\,\mathfrak b(A,V).
\]
\end{proposition}
\begin{proof}
\emph{Step 1. A scalar kernel with a vector factorization.}
For bounded measurable $u,v:(a,b)\to\C^d$ consider
\[
 Sf(y)=\int_a^y v(y)^*u(x)f(x)\,dx.
\]
Let $e_u=u/|u|$ where $u\ne0$ and take a fixed unit vector on its zero set. Define $e_v$ in the same way. Put
\[
 A_u=|u|e_ue_u^*,\qquad V_v=|v|e_ve_v^*.
\]
These matrices are bounded and positive semidefinite. Since $A_ue_u=u$ and $V_vz=e_v(v^*z)$, their associated vector operator sends $e_uf$ to $e_vSf$. Both multiplications by unit vectors are isometries. Moreover
\[
 V_v(y)A_u(x)=e_v(y)\big(v(y)^*u(x)\big)e_u(x)^*.
\]
The matrix $e_v(y)e_u(x)^*$ has a single nonzero singular value equal to one. Hence the Hilbert--Schmidt norm of the product is exactly $|v(y)^*u(x)|$, including when a factor vanishes. Applying \eqref{hsenergy} to $A_u,V_v$ gives
\begin{equation}\label{scalarbound}
 \|S\|_{2\to2}\le2\sqrt d\sup_{a<t<b}
 \left(\int_t^b\int_a^t|v(y)^*u(x)|^2\,dx\,dy\right)^{1/2}.
\end{equation}

\emph{Step 2. Recovering the vector norm by duality.}
Fix $g,h\in L^2((a,b);\C^d)$ and write $g=|g|e$, $h=|h|\eta$ with measurable unit directions as above. Take $u(x)=A(x)e(x)$ and $v(y)=V(y)\eta(y)$. Self-adjointness of $V$ gives
\[
 |v(y)^*u(x)|=|\eta(y)^*V(y)A(x)e(x)|\le\|V(y)A(x)\|_{\op}.
\]
The double integral below is absolutely convergent because the coefficients are bounded and $g,h$ are integrable on a finite interval. With the operator $S$ for these choices of $u,v$,
\begin{align*}
 \left|\int_a^b h(y)^*Hg(y)\,dy\right|
 &=\left|\int_a^b |h(y)|\int_a^y v(y)^*u(x)|g(x)|\,dx\,dy\right|\\
 &\le\|h\|_2\|S(|g|)\|_2\\
 &\le2\sqrt d\,\mathfrak b(A,V)\|h\|_2\|g\|_2.
\end{align*}
Although $S$ depends on both directions, the last bound is independent of them. Taking the supremum over unit $h$ and then over unit $g$ proves the claim.
\end{proof}

\subsection{General weights and the sharper necessary bound}
Return to $A=U^{-1}$ on the half-line. Assume first $B_2<\infty$. On the sets \eqref{exhaustion} put
\[
 A_n=\ind_{\Omega_n}A,\qquad V_n=\ind_{\Omega_n}V,
 \qquad H_ng(y)=V_n(y)\int_0^y A_n(x)g(x)\,dx.
\]
These bounded coefficients vanish outside $(1/n,n)$ and may be singular. Proposition~\ref{finite} applies since it allows positive semidefinite coefficients. For $y>r$ the triangle inequality and Cauchy--Schwarz yield
\[
 |S_{r,n}g(y)|\le\ind_{\Omega_n}(y)
 \left(\int_{\Omega_n\cap(0,r)}k(x,y)^2dx\right)^{1/2}\|g\|_2.
\]
Squaring and integrating in $y$ gives $\|S_{r,n}\|\le B_2$. Omitting both restrictions to $\Omega_n$ gives $M_2\le B_2$. Also $S_{r,n}=\ind_{\Omega_n}S_r\ind_{\Omega_n}$, whence $\|S_{r,n}\|\le M_2$. The characteristic on the finite interval with coefficients $A_n,V_n$ is at most $B_2$ because the kernel is restricted in both variables. Applying Proposition~\ref{finite} and Proposition~\ref{reduction} separately and extending by zero gives
\[
 \|H_n\|_{2\to2}\le \min\{2dM_2,2\sqrt d\,B_2\}=:\Lambda.
\]

For each $y>0$ and $g\in L^2$, Lemma~\ref{integrability} gives $\int_0^y\|A(x)\|_{\op}|g(x)|dx<\infty$. Dominated convergence implies
\[
 \left|\int_0^y(A-A_n)g\,dx\right|
 \le\int_0^y\ind_{\Omega_n^c}(x)\|A(x)\|_{\op}|g(x)|dx\longrightarrow0.
\]
Since $V_n(y)=V(y)$ eventually for almost every $y$, we have $H_ng\to Hg$ pointwise almost everywhere. Fatou's lemma gives
\[
 \|Hg\|_2^2\le\liminf_n\|H_ng\|_2^2\le\Lambda^2\|g\|_2^2.
\]
This proves $N_2\le\Lambda$. Conversely, $S_r=\ind_{(r,\infty)}H\ind_{(0,r)}$ gives $M_2\le N_2$.

For the sharper necessity, recall that $\|K\|_{\HS}^2=\sum_{i,j}|K_{ij}|^2$ for a matrix $K$. Rowwise Cauchy--Schwarz yields $\|K\|_{\op}\le\|K\|_{\HS}$. For an integral operator $S$ with square-integrable matrix kernel $K$ on $Y\times X$, take a scalar orthonormal basis $\{\varphi_l\}$ of $L^2(X)$. The vectors $\varphi_l e_j$ form an orthonormal basis of $L^2(X;\C^d)$. Parseval and Tonelli give
\begin{align*}
 \|S\|_{\HS}^2&=\sum_{l,j}\|S(\varphi_l e_j)\|_2^2\\
 &=\sum_{i,j}\int_Y\sum_l\left|\int_X K_{ij}(y,x)\varphi_l(x)dx\right|^2dy\\
 &=\int_Y\int_X\|K(y,x)\|_{\HS}^2dx\,dy.
\end{align*}
Here the complex conjugates of an orthonormal basis also form an orthonormal basis. If $S$ has rank $m\le d$, the eigenvalues $\sigma_j^2$ of $S^*S$ on $(\ker S)^\perp$ are bounded by $\|S\|^2$. Using an eigenbasis gives $\|S\|_{\HS}^2=\sum_{j=1}^m\sigma_j^2\le d\|S\|^2$. Apply these facts to the bounded restricted kernels to obtain
\begin{align*}
 \int_{Y_n}\int_{X_n}k(x,y)^2dx\,dy
 &\le\int_{Y_n}\int_{X_n}\|V(y)A(x)\|_{\HS}^2dx\,dy\\
 &=\|S_{r,n}\|_{\HS}^2\le d\|S_{r,n}\|^2\le d\|S_r\|^2.
\end{align*}
Taking $n\to\infty$ by monotone convergence, then taking square roots and the supremum over $r$, gives $B_2\le\sqrt d M_2$. This last argument only requires uniform boundedness of the restrictions $S_r$ on test functions, so it also proves $B_2<\infty$ if $M_2<\infty$ is the starting hypothesis. Combining $B_2\le\sqrt d M_2$ with $M_2\le N_2$ yields the lower bound in \eqref{best}. We have now proved all the inequalities in Theorem~\ref{optimal}.

\subsection{Approximation by genuine matrix weights}\label{approximation}
It remains to prove optimality. For the next constructions, let $A_0,V_0$ be bounded positive semidefinite coefficients of bounded support on the half-line. Denote by $N_0,M_0,B_0$ the norm, the supremum of the restriction norms, and the rectangle characteristic computed from the kernel $K_0(y,x)=V_0(y)A_0(x)$. These quantities are meaningful even when $A_0$ is singular. To obtain admissible weights put
\begin{equation}\label{regularize}
 A_\delta(x)=A_0(x)+\delta e^{-x}I_d,\qquad
 U_\delta=A_\delta^{-1},\qquad V_\delta(y)=V_0(y)+\delta e^{-y}I_d
\end{equation}
for $\delta>0$. On any compact subinterval with right endpoint $b$, both $A_\delta$ and $V_\delta$ dominate $\delta e^{-b}I_d$. Thus they and their inverses are locally bounded. Write $N_\delta,M_\delta,B_\delta$ for the quantities corresponding to these weights. We claim that
\begin{equation}\label{converge}
 (N_\delta,M_\delta,B_\delta)\longrightarrow(N_0,M_0,B_0)
 \qquad(\delta\downarrow0).
\end{equation}
Indeed, the difference of the product kernels is
\[
 \Delta_\delta(y,x)=\delta e^{-x}V_0(y)+\delta e^{-y}A_0(x)
                   +\delta^2 e^{-(x+y)}I_d.
\]
With $\|A_0\|_{2,\HS}^2=\int_0^\infty\|A_0(x)\|_{\HS}^2dx$ and the analogous notation for $V_0$, the triangle inequality on the whole product space gives
\[
 E_\delta:=\|\Delta_\delta\|_{L^2_{x,y}(\HS)}
 \le\frac{\delta}{\sqrt2}(\|A_0\|_{2,\HS}+\|V_0\|_{2,\HS})
       +\frac{\sqrt d}{2}\delta^2\longrightarrow0.
\]
Here $\|e^{-x}\|_2=1/\sqrt2$. By the Hilbert--Schmidt formula above, restricting this difference to the triangle or to any rectangle $x<r<y$ gives an operator of norm at most $E_\delta$. The reverse triangle inequality gives $|N_\delta-N_0|\le E_\delta$ and $|M_\delta-M_0|\le E_\delta$. For each rectangle the difference of the two scalar $L^2$ norms of the matrix operator norms is also at most $E_\delta$, since
\[
 \big|\|K_0+\Delta_\delta\|_{\op}-\|K_0\|_{\op}\big|
 \le\|\Delta_\delta\|_{\op}\le\|\Delta_\delta\|_{\HS}.
\]
Taking the supremum over rectangles proves $|B_\delta-B_0|\le E_\delta$. This proves \eqref{converge}. In particular we may pass to ratios whose limiting denominator is positive.

\subsection{Orthogonal projections and the lower constant}
Let $P_j=e_je_j^*$ be the coordinate projections on $\C^d$ and put
\[
 I_j=(j-1,j),\qquad J_j=(d+j-1,d+j),\qquad 1\le j\le d.
\]
Define $A_0=\sum_j\ind_{I_j}P_j$ and $V_0=\sum_j\ind_{J_j}P_j$. Since $P_iP_j=0$ when $i\ne j$ and $P_j^2=P_j$,
\[
 K_0(y,x)=\sum_{j=1}^d\ind_{J_j}(y)\ind_{I_j}(x)P_j.
\]
All nonzero products lie across the cut $r=d$, so the entire triangular operator equals this one restriction. The output intervals are disjoint and have length one. By Cauchy--Schwarz on each input interval,
\[
 \|H_0g\|_2^2=\sum_{j=1}^d\left|\int_{I_j}e_j^*g(x)\,dx\right|^2
 \le\sum_{j=1}^d\int_{I_j}|e_j^*g(x)|^2dx\le\|g\|_2^2.
\]
For $g=\ind_{I_1}e_1$ the output is $\ind_{J_1}e_1$, so $N_0=M_0=1$. On each of the $d$ disjoint rectangles $I_j\times J_j$ the kernel has operator norm one. The cut $d$ captures all of them, giving $B_0^2=\sum_j|I_j||J_j|=d$. By \eqref{converge}, genuine diagonal weights therefore satisfy
\[
 \frac{N_\delta}{B_\delta}\to\frac1{\sqrt d},\qquad
 \frac{N_\delta}{M_\delta}\to1,\qquad
 \frac{B_\delta}{M_\delta}\to\sqrt d.
\]
This proves three of the asserted extremal values. To see that $\inf B_2/M_2=1$, take $U(x)=e^x I_d$ and $V(y)=e^{-y}I_d$. On each rectangle $x<r<y$ the scalar factor is $e^{-y}e^{-x}$. Its $L^2$ norm on that rectangle is the product of the two one-variable norms. This product is also the operator norm of the restriction, by Cauchy--Schwarz with equality on $g(x)=\ind_{(0,r)}(x)e^{-x}e_1$. Taking suprema gives $0<B_2=M_2<\infty$.

\subsection{Separated exponential scales and the upper constants}
Fix $R>1$ and let $\lambda_j=R^{j-1}$, $1\le j\le d$. Define
\[
 k_R(s)=\sum_{j=1}^d 2\lambda_j e^{-\lambda_j s}\quad(s>0),\qquad
 S_{R,L}f(y)=\int_0^y k_R(y-x)f(x)\,dx\quad(0<y<L).
\]
We first compute the three quantities for this scalar kernel. We will then realize it by matrix coefficients in dimension $d$.

\emph{Step 1. The triangular operator norm.}
Extending the input and kernel by zero to the real line, Young's inequality gives $\|S_{R,L}\|\le\|k_R\|_1=2d$. For the unit input $f_L=L^{-1/2}\ind_{(0,L)}$,
\[
 \|S_{R,L}f_L\|_2^2
 =\frac1L\int_0^L\left(\sum_{j=1}^d 2(1-e^{-\lambda_j y})\right)^2dy.
\]
The integrand is bounded and converges to $(2d)^2$. Its averages have the same limit, as one sees by splitting at a fixed large point and then letting $L\to\infty$. Hence
\begin{equation}\label{exNorm}
 \lim_{L\to\infty}\|S_{R,L}\|=2d.
\end{equation}

\emph{Step 2. The rectangle characteristic.}
Write $B_{R,L}$ for the supremum over $0<r<L$ of the $L^2$ norm of the scalar kernel on $0<x<r<y<L$. Under $u=r-x$, $v=y-r$, this rectangle becomes $(0,r)\times(0,L-r)$ and the kernel becomes $k_R(u+v)$. Taking $r=L/2$ for the lower bound and enlarging to the quadrant for the upper bound gives
\[
 \int_0^{L/2}\int_0^{L/2} k_R(u+v)^2du\,dv
 \le B_{R,L}^2\le\int_0^\infty\int_0^\infty k_R(u+v)^2du\,dv=:B_R^2.
\]
Monotone convergence shows $B_{R,L}\to B_R$. Substituting $s=u+v$ and integrating $u$ from zero to $s$ gives
\begin{align*}
 B_R^2&=\int_0^\infty s k_R(s)^2ds
 =4\sum_{i,j=1}^d\frac{\lambda_i\lambda_j}{(\lambda_i+\lambda_j)^2}\\
 &=d+8\sum_{i<j}\frac{\lambda_i\lambda_j}{(\lambda_i+\lambda_j)^2}.
\end{align*}
Here $\int_0^\infty se^{-as}ds=a^{-2}$ by integration by parts, and each diagonal term contributes one. For $i<j$ each fraction is at most $\lambda_i/\lambda_j=R^{-(j-i)}$. Therefore
\begin{equation}\label{exB}
 d\le B_R^2\le d+8\sum_{l=1}^{d-1}(d-l)R^{-l}
 \le d+\frac{8d}{R-1},\qquad B_R\longrightarrow\sqrt d.
\end{equation}

\emph{Step 3. The largest restriction norm.}
Write $M_{R,L}$ for the supremum of the norms of the restrictions of $S_{R,L}$ across a cut. The same reflection and translation are isometries on the input and output intervals. Thus these norms are those of the rectangular restrictions of the operator $W_R$ on $L^2(0,\infty)$ with kernel
\[
 k_R(u+v)=\sum_{j=1}^d\phi_j(v)\phi_j(u),\qquad
 \phi_j(s)=\sqrt{2\lambda_j}e^{-\lambda_j s}.
\]
Let $J:\C^d\to L^2(0,\infty)$ send $c$ to $\sum_j c_j\phi_j$. Then $W_R=JJ^*$ and $G_R=J^*J$ is the Gram matrix
\[
 (G_R)_{ij}=\int_0^\infty\phi_i(s)\phi_j(s)ds
 =\frac{2\sqrt{\lambda_i\lambda_j}}{\lambda_i+\lambda_j}.
\]
Consequently $\|W_R\|=\|J\|^2=\|G_R\|_{\op}$. Denote multiplication by $\ind_{(0,L/2)}$ by $P_L$. The middle cut and the contraction property of restrictions give
\[
 \|P_LW_RP_L\|\le M_{R,L}\le\|W_R\|.
\]
The square of the Hilbert--Schmidt norm of $W_R-P_LW_RP_L$ is the integral of $k_R(u+v)^2$ outside the square $(0,L/2)^2$ in the quadrant. It tends to zero by Step 2. Thus $M_{R,L}\to\|G_R\|_{\op}$ as $L\to\infty$. The diagonal entries of $G_R$ equal one and the other entries satisfy $|(G_R)_{ij}|\le2R^{-|i-j|/2}$. For fixed $d$ this yields $\|G_R-I_d\|_{\op}\le\|G_R-I_d\|_{\HS}\to0$. In particular,
\begin{equation}\label{exM}
 \lim_{R\to\infty}\lim_{L\to\infty}M_{R,L}=1.
\end{equation}

\emph{Step 4. Realization by matrix coefficients.}
For fixed $R,L$ choose real column vectors with entries
\[
 u_j(x)=\sqrt{2\lambda_j}e^{\lambda_j x},\qquad
 v_j(y)=\sqrt{2\lambda_j}e^{-\lambda_j y}.
\]
Write $e(x)=u(x)/|u(x)|$ and $\eta(y)=v(y)/|v(y)|$. On the half-line put
\[
 A_0(x)=\ind_{(0,L)}(x)\frac{u(x)u(x)^*}{|u(x)|},\qquad
 V_0(y)=\ind_{(0,L)}(y)\frac{v(y)v(y)^*}{|v(y)|}.
\]
These are bounded positive semidefinite coefficients of bounded support for fixed $R,L$. For $0<x<y<L$ their product is
\[
 V_0(y)A_0(x)=\eta(y)(v(y)^*u(x))e(x)^*
 =k_R(y-x)\eta(y)e(x)^*.
\]
Its operator norm is exactly $k_R(y-x)$, so $B_0=B_{R,L}$. On $(0,L)$ the vector operator sends $g$ to $\eta S_{R,L}(e^*g)$ and is zero outside that interval. The map $g\mapsto e^*g$ is contractive and has the isometric right inverse $f\mapsto ef$. Multiplication by $\eta$ is also isometric. Testing on $ef$ gives the reverse norm inequality, so $N_0=\|S_{R,L}\|$. These pointwise maps commute with restriction to any subinterval. The same two inequalities therefore hold at each cut, proving $M_0=M_{R,L}$.

\emph{Step 5. The order of the limits.}
Apply \eqref{regularize} to these coefficients for fixed $R,L$, and denote the resulting quantities by $N_{R,L,\delta}$, $B_{R,L,\delta}$ and $M_{R,L,\delta}$. By \eqref{converge}, their limits as $\delta\downarrow0$ are the three quantities just computed. All limiting denominators are positive. Equations \eqref{exNorm}--\eqref{exM} now give
\begin{align*}
 \lim_{R\to\infty}\lim_{L\to\infty}\lim_{\delta\downarrow0}
 \frac{N_{R,L,\delta}}{B_{R,L,\delta}}
 &=\lim_{R\to\infty}\frac{2d}{B_R}=2\sqrt d,\\
 \lim_{R\to\infty}\lim_{L\to\infty}\lim_{\delta\downarrow0}
 \frac{N_{R,L,\delta}}{M_{R,L,\delta}}
 &=\lim_{R\to\infty}\frac{2d}{\|G_R\|_{\op}}=2d.
\end{align*}
In particular, for any prescribed positive error we first choose $R$ large, then $L$ large for this $R$, and finally $\delta$ small for this pair. This produces a single admissible pair of weights for which both ratios are within the prescribed error of the upper constants. No uniform approximation in $R$ or $L$ is needed. Together with the projection and scalar examples, this proves every sharpness assertion of Theorem~\ref{optimal}.

\section{Disjoint intervals for \texorpdfstring{$1\le q<p\le\infty$}{1 <= q < p <= infinity}}\label{large-small}
We prove Theorem~\ref{large-to-small}. Throughout this section $1/r=1/q-1/p>0$. The exponent $r$ arises from the norm of a diagonal map from $\ell^p$ to $\ell^q$. To use this fact in the sufficiency proof, we replace the entire input prefix at each cut by the immediately preceding interval.

\subsection{Local restrictions and preliminary integrability}
For $I=(a,b)$, $0<a<t<b<\infty$, define
\[
 S_{I,t}g(y)=\ind_{(t,b)}(y)V(y)\int_a^t A(x)g(x)\,dx,
 \qquad A=U^{-1}.
\]
We view the input and output as extended by zero outside their respective intervals. Put
\begin{equation}\label{cutfamily}
 M(I)=\sup_{a<t<b}\|S_{I,t}\|_{p\to q},\qquad
 \mathfrak M=\sup_{\mathcal I}\left(\sum_{I\in\mathcal I}M(I)^r\right)^{1/r},
\end{equation}
with the same families as in \eqref{disjoint-characteristic}. Write $\mathfrak B=\mathfrak B_{p,q}(U,V)$. We first explain why these restrictions are well defined under either hypothesis of the theorem.

If $N_{p,q}<\infty$, the proof in Section~\ref{necessity} on the bounded sets $\Omega_n$ gives $[U,V]_{p,q}\le dN_{p,q}$. Indeed, the proof of Lemma~\ref{rank} only uses the two triangle inequalities and the representation of the input functionals, with no ordering of the exponents. If instead $\mathfrak B<\infty$, fix $t>0$. For all sufficiently large $n$, take the single interval $(1/n,n)$ with cut $t$. Then
\[
 \left(\int_t^n\left(\int_{1/n}^t k(x,y)^{p'}dx\right)^{q/p'}dy\right)^{1/q}\le\mathfrak B.
\]
First the inner integrals and then the outer integrals increase to their limits. Monotone convergence and the supremum over $t$ give $[U,V]_{p,q}\le\mathfrak B$.

In both cases put $B=[U,V]_{p,q}<\infty$. Lemma~\ref{integrability} gives $\|A\|_{\op}\in L^{p'}(0,t)$ for every $t>0$. We also need $\|V\|_{\op}\in L^q(t,\infty)$. Since $A$ is positive definite almost everywhere, the sets $\{x\in(0,t):\lambda_{\min}(A(x))\ge1/l\}$ cover $(0,t)$ up to a null set as $l$ ranges over positive integers. Choose one such set $E_0$ of positive measure and put $c_0=1/l$. On it, $|A(x)z|\ge c_0|z|$ for every $z$. Taking $z=V(y)e$ and the supremum over unit $e$ gives
\[
 k(x,y)=\|A(x)V(y)\|_{\op}\ge c_0\|V(y)\|_{\op}.
\]
Restricting the input integral to $E_0$ yields $B\ge c_0|E_0|^{1/p'}\big\|\|V\|_{\op}\big\|_{L^q(t,\infty)}$. In particular all local coefficient norms needed below are finite.

For any cut in $I$, H\"older in $x$ gives
\[
 |S_{I,t}g(y)|\le\ind_{(t,b)}(y)\|k(\cdot,y)\|_{L^{p'}(a,t)}\|g\|_{L^p(a,t)}.
\]
Taking $L^q$ norms proves $\|S_{I,t}\|_{p\to q}\le b_{p,q}(I,t)$. For the reverse comparison, restrict both variables to $\Omega_n$ as in \eqref{exhaustion}. The restricted operator has rank at most $d$, since it factors through the vector $\int_{(a,t)\cap\Omega_n}Ag\in\C^d$. Its norm is at most $\|S_{I,t}\|_{p\to q}$ by restriction and extension by zero. Lemma~\ref{rank} bounds the restricted mixed norm by $d\|S_{I,t}\|_{p\to q}$. Monotone convergence in both variables removes the restrictions. Taking suprema over cuts, then $\ell^r$ norms over disjoint families, gives
\begin{equation}\label{pqcompare}
 M(I)\le\mathcal B_{p,q}(I)\le dM(I),\qquad
 \mathfrak M\le\mathfrak B\le d\mathfrak M.
\end{equation}

\subsection{Diagonal blocks and necessity}
\begin{lemma}\label{blocks}
Let $X_1,\ldots,X_n$ be disjoint measurable input sets and $Y_1,\ldots,Y_n$ disjoint measurable output sets. Let $S_j=\ind_{Y_j}S_j\ind_{X_j}$ be bounded maps from $L^p$ to $L^q$, possibly with vector values. Then
\[
 \left\|\sum_{j=1}^n S_j\right\|_{p\to q}=
 \left(\sum_{j=1}^n\|S_j\|_{p\to q}^r\right)^{1/r}.
\]
If $S_j=\ind_{Y_j}H\ind_{X_j}$ for a common bounded linear operator $H$, this quantity is at most $\|H\|_{p\to q}$.
\end{lemma}
\begin{proof}
Put $c_j=\|S_j\|_{p\to q}$ and $a_j=\|\ind_{X_j}g\|_p$. Disjointness of the $Y_j$ implies
\[
 \left\|\sum_j S_jg\right\|_q^q=\sum_j\|S_jg\|_q^q\le\sum_j c_j^q a_j^q.
\]
For finite $p$, the exponents $r/q$ and $p/q$ are conjugate. Applying H\"older to the sum and taking the $q$th root yields $\|(c_ja_j)\|_{\ell^q}\le\|c\|_{\ell^r}\|a\|_{\ell^p}$. For $p=\infty$ use $a_j\le\|a\|_{\ell^\infty}$ and $r=q$. In either case $\|a\|_{\ell^p}\le\|g\|_p$ by disjointness of the input sets.

For the reverse inequality omit the zero blocks. If all blocks vanish there is nothing to prove. For $0<\delta<1$ choose $g_j$ supported on $X_j$ with norm one and $\|S_jg_j\|_q\ge(1-\delta)c_j$. This is possible by the definition of the norm and restriction to $X_j$. For $p<\infty$, put $g=\sum_j c_j^{r/p}g_j$. Then $\|g\|_p^p=\sum_j c_j^r$ and $S_ig=c_i^{r/p}S_ig_i$. Since $q+rq/p=r$,
\[
 \left\|\sum_i S_i g\right\|_q^q\ge(1-\delta)^q\sum_i c_i^{q+rq/p}
 =(1-\delta)^q\sum_i c_i^r.
\]
Divide the output norm by the input norm and use $1/q-1/p=1/r$. For $p=\infty$ take $g=\sum_jg_j$, so $\|g\|_\infty=1$ and the output norm is at least $(1-\delta)(\sum_jc_j^q)^{1/q}$. Let $\delta\downarrow0$ in both cases.

For the last assertion, average over the $2^n$ choices of signs $\varepsilon_j\in\{-1,1\}$ with equal probabilities. Multiplication by either $P_\varepsilon=\sum_j\varepsilon_j\ind_{X_j}$ or $Q_\varepsilon=\sum_j\varepsilon_j\ind_{Y_j}$ is contractive on its respective space. Expanding the finite average gives
\[
 \mathbb E(Q_\varepsilon HP_\varepsilon)
 =\sum_{i,j}\mathbb E(\varepsilon_i\varepsilon_j)\ind_{Y_i}H\ind_{X_j}
 =\sum_j S_j,
\]
since the mean of $\varepsilon_i\varepsilon_j$ is zero for $i\ne j$ and one for $i=j$. By the triangle inequality the norm of this average is at most the average of the norms, each at most $\|H\|_{p\to q}$.
\end{proof}

Suppose $N_{p,q}<\infty$. For any finite disjoint family $I_j=(a_j,b_j)$ choose $t_j\in I_j$, $X_j=(a_j,t_j)$ and $Y_j=(t_j,b_j)$. Then $S_{I_j,t_j}=\ind_{Y_j}H\ind_{X_j}$, since $x<y$ throughout each rectangle. Lemma~\ref{blocks} gives
\[
 \left(\sum_j\|S_{I_j,t_j}\|_{p\to q}^r\right)^{1/r}\le N_{p,q}.
\]
For each $j$ choose cuts approaching the supremum $M(I_j)$. There are finitely many intervals, so passage to the limit in this sum gives the same inequality with $M(I_j)$ in each term. Taking the supremum over families and using \eqref{pqcompare} proves
\begin{equation}\label{pqnecessary}
 \mathfrak M\le N_{p,q},\qquad \mathfrak B\le dN_{p,q}.
\end{equation}

\subsection{Two local estimates for the induction}
Fix a finite interval $J=(a,b)$ and finite-dimensional Hilbert spaces $F,E$. Let $A(x):F\to E$ and $D(y):E\to F$ be measurable with operator norms in $L^{p'}(J)$ and $L^q(J)$ respectively. Define
\[
 H_Jg(y)=D(y)\int_a^y A(x)g(x)\,dx.
\]
For $K=(u,v)\subseteq J$ and $u<t<v$, write $S_{K,t}g=\ind_{(t,v)}D(\cdot)\int_u^t Ag$. Use $M(K)$ and $\mathfrak M(J)$ as in \eqref{cutfamily}, with all finite disjoint families of subintervals of $J$ allowed, including $J$ itself. If coefficients change, we specify them by subscripts. The notation $\|A\|_{L^{p'}(K)}$ for operator functions refers to the norm of their pointwise operator norms.

For pairwise disjoint $I_1,\ldots,I_n\subseteq J$ we have
\begin{equation}\label{packing}
 \sum_{j=1}^n\mathfrak M(I_j)^r\le\mathfrak M(J)^r.
\end{equation}
Indeed, choose in each $I_j$ a finite family whose sum of $r$th powers is within $\delta/n$ of its supremum. Their union is disjoint in $J$. Thus the sum on the left is at most $\mathfrak M(J)^r+\delta$. Let $\delta\downarrow0$. All suprema here are finite since H\"older bounds $\|H_J\|$ by $\|A\|_{L^{p'}(J)}\|D\|_{L^q(J)}$, and Lemma~\ref{blocks} applies to its restrictions.

\begin{lemma}\label{rank-one-block-estimate}
Suppose the matrix kernel of a triangular operator on $I$ is bounded in operator norm by $a_0(x)b_0(y)$ with nonnegative $a_0\in L^{p'}(I)$ and $b_0\in L^q(I)$. Both its operator norm and its disjoint-interval characteristic $\mathfrak M(I)$ are at most $\|a_0\|_{L^{p'}(I)}\|b_0\|_{L^q(I)}$.
\end{lemma}
\begin{proof}
At $y$ the output has norm at most $b_0(y)\int_I a_0(x)|g(x)|dx$. H\"older and the $L^q$ norm give the first assertion. On any subinterval $K$ the same argument for each cut gives
\[
 M(K)\le\|a_0\|_{L^{p'}(K)}\|b_0\|_{L^q(K)}.
\]
For a finite disjoint family $\mathcal J$ in $I$ it follows that
\begin{align*}
 \left(\sum_{K\in\mathcal J} M(K)^r\right)^{1/r}
 &\le\|a_0\|_{L^{p'}(I)}\left(\sum_{K\in\mathcal J}\|b_0\|_{L^q(K)}^r\right)^{1/r}\\
 &\le\|a_0\|_{L^{p'}(I)}\left(\sum_{K\in\mathcal J}\int_K b_0(y)^qdy\right)^{1/q}\\
 &\le\|a_0\|_{L^{p'}(I)}\|b_0\|_{L^q(I)}.
\end{align*}
The second inequality uses $q\le r$, so the $\ell^r$ norm is bounded by the $\ell^q$ norm. The last uses disjointness. Taking the supremum proves the claim with no factor depending on the size of the family.
\end{proof}

\subsection{The norm of a prescribed moment}
Assume in addition that $A(x)$ maps onto $E$ almost everywhere. For a nonempty open subinterval $X\subseteq J$ put
\[
 J_Xu=\int_X A(x)u(x)\,dx,\qquad
 \rho_X(\xi)=\|A(\cdot)^*\xi\|_{L^{p'}(X;F)},\qquad
 \rho_X^*(z)=\sup_{\xi\ne0}\frac{|\xi^*z|}{\rho_X(\xi)}.
\]
H\"older gives $|J_Xu|\le\|A\|_{L^{p'}(X)}\|u\|_{L^p(X)}$. For $\xi\ne0$, injectivity of $A(x)^*$ gives $A(x)^*\xi\ne0$ almost everywhere on $X$. Thus $\rho_X$ is positive on nonzero vectors. Homogeneity and Minkowski give the remaining norm axioms.

\begin{lemma}\label{moment}
The map $J_X$ is onto and, for every $z\in E$,
\begin{equation}\label{leastinput}
 \rho_X^*(z)=\inf\{\|u\|_{L^p(X;F)}:J_Xu=z\}.
\end{equation}
In particular, if $X=(u,t)$ and $Y=(t,v)$, then
\begin{equation}\label{momentoutput}
 \|D(\cdot)z\|_{L^q(Y)}\le M((u,v))\rho_X^*(z).
\end{equation}
\end{lemma}
\begin{proof}
The norm of the scalar functional $w\mapsto\xi^*J_Xw$ equals $\rho_X(\xi)$. Indeed its density is $h=A(\cdot)^*\xi$. H\"older gives the upper bound. When $p<\infty$, testing with $|h|^{p'-2}h$ gives equality after normalization. When $p=\infty$, test with $h/|h|$. Both tests are set equal to zero where $h=0$, and the zero functional is immediate. In particular the argument needs no representation of arbitrary functionals on $L^\infty$.

If $\operatorname{ran}J_X$ were a proper subspace of $E$, a nonzero vector perpendicular to it would give a zero functional, contradicting positivity of $\rho_X$. Thus every $z$ has a preimage. Denote the infimum in \eqref{leastinput} by $\nu(z)$. Scaling preimages proves homogeneity. Adding preimages within $\delta$ of their respective infima and letting $\delta\downarrow0$ proves the triangle inequality. The bound for $J_X$ gives $|z|\le\|A\|_{L^{p'}(X)}\nu(z)$, so $\nu$ is a norm. For every preimage $w$ of $z$,
\[
 |\xi^*z|\le\rho_X(\xi)\|w\|_p.
\]
Taking the infimum gives $\nu^*(\xi)\le\rho_X(\xi)$. Conversely $\nu(J_Xw)\le\|w\|_p$ gives $|\xi^*J_Xw|\le\nu^*(\xi)\|w\|_p$. Taking the functional norm proves the reverse inequality. Hence $\nu^*=\rho_X$, and finite-dimensional norm duality gives $\nu=\rho_X^*$. Explicitly, for $z\ne0$ Hahn--Banach extends $\alpha z\mapsto\alpha\nu(z)$ to a norm-one functional for $\nu$, proving the reverse inequality in the double-dual formula.

Finally, every $w$ with $J_Xw=z$ produces exactly $D(\cdot)z$ on $Y$ under the cut at $t$. Its output norm is at most $M((u,v))\|w\|_p$. Taking the infimum proves \eqref{momentoutput} without assuming a minimizing input exists.
\end{proof}

\subsection{Finite intervals and induction on the intermediate dimension}
\begin{proposition}\label{reversefinite}
For $A,D$ as above, with $A$ onto almost everywhere and $m=\dim E$, one has
\begin{equation}\label{reverseinduction}
 \|H_Jg\|_{L^q(J;F)}\le D_m\mathfrak M(J)\|g\|_{L^p(J;F)},
 \qquad D_m=2(9^m-1).
\end{equation}
\end{proposition}
\begin{proof}
When $m=0$ every product is zero and $D_0=0$. For $m\ge1$ assume the assertion holds on every finite interval with intermediate dimension $m-1$. We fix $c\in(a,b)$ and first consider $g$ vanishing on $(a,c)$. This restriction will be removed at the end of the proof. Write $\rho_t=\rho_{(a,t)}$ for $a<t\le b$.

\emph{Step 1. Choose intervals by simultaneous growth in all directions.}
Let $t_0=c$. Once $t_j<b$ is given, put
\[
 \gamma_j(t)=\min_{\rho_{t_j}(\xi)=1}\rho_t(\xi),\qquad t_j\le t\le b.
\]
The sphere is compact since $E$ is finite dimensional. For $a<s\le t\le b$, the reverse triangle inequality applied to the two truncated functions on $J$ gives
\[
 0\le\rho_t(\xi)-\rho_s(\xi)
 \le |\xi|\left(\int_s^t\|A(x)\|_{\op}^{p'}dx\right)^{1/p'}.
\]
The Euclidean norm is bounded on this sphere. Since $p'<\infty$ even for $p=\infty$, absolute continuity of the integral makes the right side uniformly small as $t-s\to0$. The minima are therefore continuous in $t$. They are nondecreasing and $\gamma_j(t_j)=1$.

If $\gamma_j(b)\ge2$, take $t_{j+1}$ to be the first point where $\gamma_j=2$. Otherwise put $t_{j+1}=b$. Stop when the new endpoint is $b$. At each step ending before $b$, homogeneity yields
\begin{equation}\label{revdouble}
 \rho_{t_{j+1}}(\xi)\ge2\rho_{t_j}(\xi)\quad(\xi\in E).
\end{equation}
Infinitely many steps would give $\rho_b(\xi)\ge2^j\rho_c(\xi)$ for arbitrarily large $j$ and a fixed $\xi\ne0$. This contradicts $0<\rho_c(\xi)\le\rho_b(\xi)<\infty$. Write $t_n=b$, $I_j=(t_j,t_{j+1})$ for $0\le j<n$. For $i<j<n$, applying \eqref{revdouble} from $t_{i+1}$ through $t_j$ gives
\begin{equation}\label{revdualdecay}
 \rho_{t_{i+1}}\le 2^{-(j-i-1)}\rho_{t_j},\qquad
 \rho_{t_j}^*(z)\le 2^{-(j-i-1)}\rho_{t_{i+1}}^*(z).
\end{equation}
The second inequality follows by taking reciprocals of the norms in the dual quotient and then the supremum. For $j=i+1$ it is equality. Only endpoints strictly below $b$ were used. On every interval, including the final one, the minimum at $t_{j+1}$ is at most two. Choose a minimizer $\xi_j$ so that
\begin{equation}\label{revslow}
 \rho_{t_j}(\xi_j)=1,\qquad \rho_{t_{j+1}}(\xi_j)\le2.
\end{equation}

\emph{Step 2. Localize the input prefix.}
The prefixes $(a,t_j)$ overlap. To control their effect on $I_j$ define
\[
 X_0=(a,c),\quad X_j=I_{j-1}\ (1\le j<n),\qquad
 L_0=(a,t_1),\quad L_j=(t_{j-1},t_{j+1})\ (1\le j<n).
\]
For every $j$, $t_j$ splits $L_j$ into $X_j$ and $I_j$. Put
\[
 \sigma_j=\rho_{X_j},\qquad \beta_j=M(L_j),\qquad \mu_j=\mathfrak M(I_j).
\]
The two constants $\beta_j$ and $\mu_j$ serve different purposes. The former controls transfer across the left endpoint of $I_j$, and the latter controls all disjoint subintervals inside $I_j$.

For $j\ge1$, identity of the integrals over the adjacent pieces and \eqref{revdouble} give
\begin{align*}
 \sigma_j(\xi)^{p'}&=\rho_{t_j}(\xi)^{p'}-\rho_{t_{j-1}}(\xi)^{p'}\\
 &\ge(1-2^{-p'})\rho_{t_j}(\xi)^{p'}\ge 2^{-p'}\rho_{t_j}(\xi)^{p'}.
\end{align*}
The final inequality is $2^{1-p'}\le1$. For $j=0$ we have $\sigma_0=\rho_c$. Hence $\sigma_j\ge\rho_{t_j}/2$ and $\sigma_j^*\le2\rho_{t_j}^*$ for all $j$. Applying \eqref{momentoutput} on $L_j$ gives
\begin{equation}\label{revlocalize}
 \|D(\cdot)z\|_{L^q(I_j)}\le\beta_j\sigma_j^*(z)\le2\beta_j\rho_{t_j}^*(z).
\end{equation}
Intervals $L_j$ with even indices are pairwise disjoint, as are those with odd indices. Indeed the right endpoint of $L_j$ is the left endpoint of $L_{j+2}$ whenever both exist. Applying the definition to each family and \eqref{packing} to the $I_j$ yields
\begin{equation}\label{revsums}
 \sum_j\beta_j^r\le2\mathfrak M(J)^r,\qquad
 \|\beta\|_{\ell^r}\le2^{1/r}\mathfrak M(J)\le2\mathfrak M(J),\qquad
 \|\mu\|_{\ell^r}\le\mathfrak M(J).
\end{equation}

\emph{Step 3. Sum the contributions of earlier intervals.}
Write $f_i=\|g\|_{L^p(I_i)}$, $z_i=\int_{I_i}A(x)g(x)dx$ and extend the finite sequence $f$ by zero to $\mathbb Z$. The $I_i$ partition $(c,b)$ up to finitely many endpoints, so $\|f\|_{\ell^p}=\|g\|_p$ also when $p=\infty$, using the maximum of the essential suprema. Since $g$ vanishes before $c$, for $y\in I_j$ we have
\[
 H_Jg(y)=\underbrace{D(y)\sum_{i<j}z_i}_{H_{\rm far}g(y)}
 +\underbrace{D(y)\int_{t_j}^y A(x)g(x)dx}_{H_{\rm loc}g(y)}.
\]
Set both terms equal to zero below $c$. The input $\ind_{I_i}g$ realizes $z_i$ on $(a,t_{i+1})$, so \eqref{leastinput} gives $\rho_{t_{i+1}}^*(z_i)\le f_i$. By the triangle inequality, \eqref{revlocalize} and \eqref{revdualdecay},
\[
 \|H_{\rm far}g\|_{L^q(I_j)}\le2\beta_j\sum_{i<j}\rho_{t_j}^*(z_i)
 \le2\beta_j\sum_{i<j}2^{-(j-i-1)}f_i.
\]
Let $w_l=2^{-(l-1)}$ for $l\ge1$ and zero otherwise. The sum equals $(w*f)_j$. By the triangle inequality for shifted sequences,
$\|w*f\|_{\ell^p}\le\sum_l w_l\|f\|_{\ell^p}=2\|f\|_{\ell^p}$.
For $p=\infty$ the same bound follows by taking the supremum of each shifted sequence. Summing the disjoint $q$th powers, using sequence H\"older as in Lemma~\ref{blocks}, and then \eqref{revsums}, we get
\begin{equation}\label{revfar}
 \|H_{\rm far}g\|_q\le2\|\beta\|_{\ell^r}\|w*f\|_{\ell^p}
 \le8\mathfrak M(J)\|g\|_p.
\end{equation}

\emph{Step 4. Remove one direction on each interval.}
Extend $\alpha\xi_j\mapsto\alpha$ from its one-dimensional domain to a norm-one functional for $\rho_{t_j}$ by Hahn--Banach. This is possible by \eqref{revslow}. Represent the extension by $\xi\mapsto w_j^*\xi$, so $\rho_{t_j}^*(w_j)=1$ and $\xi_j^*w_j=1$. Set $P_j=w_j\xi_j^*$ and $Q_j=I_E-P_j$. We have $P_j^2=P_j$, $\xi_j^*Q_j=0$, and $Q_jz=z$ if $\xi_j^*z=0$. It follows that $E_j=\operatorname{ran}Q_j=\ker\xi_j^*$ has dimension $m-1$.

Split the local operator into $H_{j,1}$ and $H_{j,2}$ by inserting $P_j$ and $Q_j$, respectively, between $D(y)$ and $A(x)$. The first kernel has operator norm
\[
 \|D(y)P_jA(x)\|_{\op}=|D(y)w_j|\,|A(x)^*\xi_j|.
\]
By \eqref{revlocalize}, $\|D(\cdot)w_j\|_{L^q(I_j)}\le2\beta_j$. By \eqref{revslow}, $\|A(\cdot)^*\xi_j\|_{L^{p'}(I_j)}\le\rho_{t_{j+1}}(\xi_j)\le2$. Denote the disjoint-interval characteristics of the two local operators by $\mathfrak M_{j,1}$ and $\mathfrak M_{j,2}$. Lemma~\ref{rank-one-block-estimate} gives both bounds
\begin{equation}\label{revone}
 \|H_{j,1}g\|_{L^q(I_j)}\le4\beta_j f_j,\qquad
 \mathfrak M_{j,1}(I_j)\le4\beta_j.
\end{equation}
Consequently the function equal to $H_{j,1}g$ on each $I_j$ has norm bounded by
\begin{equation}\label{revonesum}
 \left(\sum_j\|H_{j,1}g\|_{L^q(I_j)}^q\right)^{1/q}
 \le4\|\beta\|_{\ell^r}\|f\|_{\ell^p}\le8\mathfrak M(J)\|g\|_p.
\end{equation}

\emph{Step 5. Control the complementary characteristic before applying induction.}
Give $E_j$ the inherited Hilbert norm and put $A_j=Q_jA:F\to E_j$, $D_j=D|_{E_j}:E_j\to F$ on $I_j$. Since $A(x)$ maps onto $E$ almost everywhere and $Q_j$ maps onto $E_j$, $A_j$ is onto almost everywhere. Also $\|A_j(x)\|\le\|Q_j\|\|A(x)\|$ and $\|D_j(y)\|\le\|D(y)\|$, so the required coefficient integrability holds. The size of $\|Q_j\|$ is used only for this finiteness statement.

On every subinterval $K\subseteq I_j$ and at each cut, the second restriction is the original restriction minus the first. The operator triangle inequality and the supremum over cuts give $M_{j,2}(K)\le M(K)+M_{j,1}(K)$. For any finite disjoint family $\mathcal J$ inside $I_j$, Minkowski in $\ell^r$ gives
\begin{align*}
 \left(\sum_{K\in\mathcal J}M_{j,2}(K)^r\right)^{1/r}
 &\le\left(\sum_{K\in\mathcal J}M(K)^r\right)^{1/r}
 +\left(\sum_{K\in\mathcal J}M_{j,1}(K)^r\right)^{1/r}\\
 &\le\mu_j+4\beta_j.
\end{align*}
Taking the supremum gives $\mathfrak M_{j,2}(I_j)\le\mu_j+4\beta_j$. By \eqref{revsums},
\[
 \|(\mu_j+4\beta_j)_j\|_{\ell^r}\le\|\mu\|_{\ell^r}+4\|\beta\|_{\ell^r}
 \le9\mathfrak M(J).
\]
The operator $H_{j,2}$ has kernel $D_j(y)A_j(x)$ on $t_j<x<y<t_{j+1}$. The induction hypothesis in dimension $m-1$ therefore yields
\[
 \|H_{j,2}g\|_{L^q(I_j)}\le D_{m-1}(\mu_j+4\beta_j)f_j.
\]
Sequence H\"older gives
\begin{equation}\label{revtwo}
 \left(\sum_j\|H_{j,2}g\|_{L^q(I_j)}^q\right)^{1/q}
 \le9D_{m-1}\mathfrak M(J)\|g\|_p.
\end{equation}

\emph{Step 6. Close the induction and remove the initial support restriction.}
The triangle inequality in $L^q(J)$ and \eqref{revfar}, \eqref{revonesum}, \eqref{revtwo} give
\[
 \|H_Jg\|_q\le(8+8+9D_{m-1})\mathfrak M(J)\|g\|_p.
\]
With $D_0=0$, the recurrence $D_m=16+9D_{m-1}$ gives $D_m=16\sum_{l=0}^{m-1}9^l=2(9^m-1)$. All constants are independent of $c$. No step requires $q>1$, and when $q=1$, Minkowski is just the triangle inequality in $L^1$.

For general $g$ choose $c_l\downarrow a$ and put $g_l=\ind_{(c_l,b)}g$. Then $\|g_l\|_p\le\|g\|_p$. H\"older gives $\int_J\|A(x)\||g(x)|dx<\infty$. For each $y\in J$ the error in the input integral is bounded by $\int_a^{c_l}\|A(x)\||g(x)|dx\to0$. Thus $H_Jg_l\to H_Jg$ almost everywhere. Fatou applied to $|H_Jg_l|^q$ proves \eqref{reverseinduction} for all $g$, including $p=\infty$ where norm convergence of the inputs need not hold. This completes the induction.
\end{proof}

\subsection{Passage to the half-line and conclusion}
Suppose $\mathfrak B<\infty$. On $J_n=(1/n,n)$, $n\ge2$, the initial integrability argument gives $A\in L^{p'}(J_n)$ and $V\in L^q(J_n)$ in operator norm. Also $A=U^{-1}$ is invertible almost everywhere. Every family in $J_n$ is admissible in \eqref{cutfamily}, so $\mathfrak M(J_n)\le\mathfrak M$. For $g\in L^p$ extend the local output by zero outside $J_n$. Proposition~\ref{reversefinite} gives
\[
 \left\|\ind_{J_n}(y)V(y)\int_{1/n}^y A(x)g(x)dx\right\|_q
 \le D_d\mathfrak M(J_n)\|g\|_{L^p(J_n)}\le D_d\mathfrak M\|g\|_p.
\]
For fixed $y>0$, $y\in J_n$ eventually. The difference of input integrals then has norm at most $\int_0^{1/n}\|A(x)\||g(x)|dx$, which tends to zero by absolute integrability on $(0,y)$. The outputs converge to $Hg$ almost everywhere. Fatou's lemma and $q<\infty$ imply $\|Hg\|_q^q\le D_d^q\mathfrak M^q\|g\|_p^q$. Taking roots and setting $g=Uf$ proves the weighted bound. Combining this with \eqref{pqcompare} and \eqref{pqnecessary} yields
\[
 d^{-1}\mathfrak B\le\mathfrak M\le N_{p,q}\le 2(9^d-1)\mathfrak M
 \le 2(9^d-1)\mathfrak B.
\]
This proves Theorem~\ref{large-to-small}.

\subsection{Why one cut is insufficient}
Take $U(x)=V(x)=e^{-x}I_d$. Then $k(x,y)=e^{x-y}$ for $x<y$. Direct integration at a cut $t$ gives
\[
 \left(\int_t^\infty e^{-qy}dy\right)^{1/q}
 \left(\int_0^t e^{p'x}dx\right)^{1/p'}
 =q^{-1/q}(p')^{-1/p'}(1-e^{-p't})^{1/p'}.
\]
Its supremum is finite. But for $L>1$ the input $g_L=L^{-1/p}\ind_{(0,L)}e_1$ has norm one, with $L^{-1/\infty}=1$. On $(1,L)$ its output has magnitude $L^{-1/p}(1-e^{-y})$. Hence
\[
 \|Hg_L\|_q\ge(1-e^{-1})L^{-1/p}(L-1)^{1/q}\longrightarrow\infty
\]
because $1/q-1/p>0$. The new condition detects this failure directly. In each interval $(2j,2j+2)$, $j\ge1$, the midpoint cut gives the same positive product
\[
 c_{p,q}=\left(\int_0^1 e^{-qv}dv\right)^{1/q}
          \left(\int_0^1 e^{-p'u}du\right)^{1/p'}
\]
by translating and reflecting about that midpoint. Using $n$ such disjoint intervals gives $\mathfrak B\ge n^{1/r}c_{p,q}$ for every $n$.

\begin{remark}
For all $1\le p,q\le\infty$ set $1/r=\max\{0,1/q-1/p\}$. Interpret the family norm in \eqref{disjoint-characteristic} as a maximum when $r=\infty$ and use the endpoint conventions of \eqref{characteristic} on each local rectangle. For $p\le q$, this supremum of local maxima equals $[U,V]_{p,q}$. One inequality follows by enlarging each rectangle to the whole prefix and tail at the same cut. For the reverse inequality exhaust the half-line by $(1/n,n)$ at a fixed cut and use increasing convergence of the mixed norms, including essential suprema. Taking the supremum over cuts finishes the comparison. Thus Theorems~\ref{main} and~\ref{large-to-small} give one disjoint-interval criterion for the entire Banach range.
\end{remark}

\noindent{\bf AI Assistance Disclosure.} The author began working on this problem in 2024, at which time the necessity part of Theorem \ref{main} and the sufficiency at the endpoints were obtained. Recently, with the help of OpenAI's GPT-6.0 Astra and GPT-6.3 Astra, the author developed the remaining proof strategies and obtained the remaining results. All AI-assisted contributions have been carefully reviewed and verified by the author, who takes full responsibility for the content of the manuscript.

%\noindent{\bf Acknowledgment.} This work was supported by National Natural Science Foundation of China (No. 12501170). %The authors would like to thank the referee for his/her helpful comments which improve the final version of presentation.

\medskip 

%\noindent{\bf Statements and Declarations}

%\noindent{\bf Competing interest.} There are no competing interests.


\medskip

\begin{thebibliography}{99}
	
\bibitem{Beesack} P. R. Beesack, \emph{Hardy's inequality and its extensions}, Pacific J. Math. \textbf{11} (1961), 39--61.

\bibitem{BGE} G. Bennett and K.-G. Grosse-Erdmann, \emph{Weighted Hardy inequalities for decreasing sequences and functions}, Math. Ann. \textbf{334} (2006), no.~3, 489--531.

\bibitem{Bradley} J. S. Bradley, \emph{Hardy inequalities with mixed norms}, Canad. Math. Bull. \textbf{21} (1978), no.~4, 405--408.

\bibitem{CW} J. Chen and M. Wang, \emph{Fock projections on vector-valued $L^p$-spaces with matrix weights}, Acta Math. Sin. (Engl. Ser.), in press. arXiv:2408.13537

\bibitem{GP} A. Gogatishvili and L. Pick, \emph{The two-weight Hardy inequality: a new elementary and universal proof}, Proc. Amer. Math. Soc. \textbf{153} (2025), no.~7, 2875--2883. %\href{https://doi.org/10.1090/proc/16409}{doi:10.1090/proc/16409}.

\bibitem{HLP} G. H. Hardy, J. E. Littlewood and G. P\'olya, \emph{Inequalities}, reprint of the 1952 edition. Cambridge Mathematical Library. Cambridge University Press, Cambridge, 1988.

\bibitem{KK} I. S. Kac and M. G. Kre\u{\i}n, \emph{Criteria for the discreteness of the spectrum of a singular string} (Russian), Izv. Vyssh. Uchebn. Zaved. Matematika (1958), no.~2(3), 136--153.

\bibitem{Mazya} V. Maz'ya, \emph{Sobolev spaces with applications to elliptic partial differential equations}, 2nd revised and augmented ed., Grundlehren der mathematischen Wissenschaften, vol.~342, Springer, Heidelberg, 2011.

\bibitem{Muckenhoupt} B. Muckenhoupt, \emph{Hardy's inequality with weights}, Studia Math. \textbf{44} (1972), 31--38.

\bibitem{Sawyer} E. Sawyer, \emph{Weighted Lebesgue and Lorentz norm inequalities for the Hardy operator}, Trans. Amer. Math. Soc. \textbf{281} (1984), no.~1, 329--337.

\bibitem{Sinnamon} G. J. Sinnamon, \emph{Weighted Hardy and Opial-type inequalities}, J. Math. Anal. Appl. \textbf{160} (1991), no.~2, 434--445.

\bibitem{SS} G. Sinnamon and V. D. Stepanov, \emph{The weighted Hardy inequality: new proofs and the case $p=1$}, J. London Math. Soc. (2) \textbf{54} (1996), no.~1, 89--101.

\bibitem{Talenti} G. Talenti, \emph{Osservazioni sopra una classe di disuguaglianze}, Rend. Sem. Mat. Fis. Milano \textbf{39} (1969), 171--185.

\bibitem{Tomaselli} G. Tomaselli, \emph{A class of inequalities}, Boll. Un. Mat. Ital. (4) \textbf{2} (1969), 622--631.


\end{thebibliography}
\end{document}